\documentclass[entropy,article,submit,moreauthors]{Definitions/mdpi}
\definecolor{ink}{RGB}{18,55,76}
\definecolor{link}{RGB}{0,83,112}
\NewCommandCopy\PublisherGraphics\includegraphics
\renewcommand{\includegraphics}[2][]{%
\ifstrequal{#2}{Definitions/logo-mdpi.eps}
{\PublisherGraphics[#1]{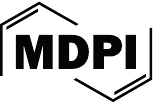}}
{\PublisherGraphics[#1]{#2}}}
\renewcommand{\cright}{\raggedright\textbf{Preprint.} \copyright{} 2026 Kaizhe Zhang and Mingkang Zhao. Licensed under \href{https://creativecommons.org/licenses/by/4.0/}{CC BY 4.0}.}
\let\linenumbers\nolinenumbers
\doinum{10.5281/zenodo.25304881}
\makeatletter
\renewcommand{\mdpi@datesblock@long}{}
\makeatother
\fancypagestyle{plain}{\fancyhf{}%
\fancyfoot[R]{\fontsize{8}{8}\selectfont\url{https://doi.org/10.5281/zenodo.25304881}}}
\firstpage{1}
\MSidnumber{0}
\pubvolume{1}
\articlenumber{0}
\pubyear{2026}
\copyrightyear{2026}
\datereceived{}
\datedecision{}
\dateaccepted{}
\datepublished{}
\Title{Which Photon Sums Retain a Spectral Decision under Unknown Brightness?}
\ifdefined\pdftexversion

\fi

\newcommand{\PfourByline}{%
\Author{Kaizhe Zhang\,\raisebox{.6ex}{\scriptsize 1,*}\orcidA{} and Mingkang Zhao\,\raisebox{.6ex}{\scriptsize 2}\orcidB{}}
\AuthorNames{Kaizhe Zhang and Mingkang Zhao}
\address{%
\affiliation{1}{School of Energy and Environment, City University of Hong Kong, Tat Chee Avenue, Kowloon, Hong~Kong~SAR,~China}
\affiliation{2}{School of Physics and Astronomy, Sun Yat-sen University, 2 Daxue Road, Zhuhai 519082, Guangdong,~China. \href{mailto:zhaomk5@mail3.sysu.edu.cn}{zhaomk5@mail3.sysu.edu.cn} (M.Z.)}}
\corres{Correspondence: \href{mailto:kaizzhang9-c@my.cityu.edu.hk}{kaizzhang9-c@my.cityu.edu.hk}}}
\newcommand{\PfourContributions}{Formal analysis and mathematical reasoning, K.Z. and M.Z. Writing---original draft, K.Z. (full manuscript), with assistance from M.Z. Writing---review and editing, M.Z. (manuscript review).}
\newcommand{\PfourFunding}{This research received no external funding.}
\newcommand{\PfourConflicts}{The authors declare no conflicts of interest.}

\PfourByline
\abstract{Which photon counts should a detector retain when the atomic data used to predict a spectrum are uncertain? We require one decision rule to control false exclusions across both AtomDB releases in a proposed 850~ks XRISM/Resolve observation. The null assigns at least one fifth of the expected sky counts in an iron peak to the transmitted resonance line of cooler gas. Under a fixed-width Poisson model, we limit false exclusions to 5\%. With a companion count and the total over all 44 peak channels, every rule has guaranteed power below 78.65\% against the hot family. Identifying the applicable release independently raises the attainable guarantee above 82.80\%. With the release still unknown, retaining the companion count and pooling 20 selected channels guarantees power above 84.25\%. We also characterize what survives compression to one signed integer sum under unknown brightness. For compound Poisson sums with finite integer increments, compact shape families, a common active lattice span and positive variance rates, drift signs determine the limiting optimal guarantee as minimum alternative brightness increases. For compact families of strictly positive channel intensities, integer weights attain the 5\% and 80\% targets at some finite minimum exactly when the normalized families have disjoint convex hulls.}
\keyword{statistical experiments; hypothesis testing; Poisson processes; lossy compression; minimax power; X-ray spectroscopy}
\theoremstyle{plain}
\newcounter{paperresult}
\newtheorem{PaperTheorem}[paperresult]{Theorem}
\newenvironment{theorem}{\begin{PaperTheorem}}{\end{PaperTheorem}}
\newtheorem{PaperLemma}[paperresult]{Lemma}
\newenvironment{lemma}{\begin{PaperLemma}}{\end{PaperLemma}}
\newtheorem{PaperProposition}[paperresult]{Proposition}
\newenvironment{proposition}{\begin{PaperProposition}}{\end{PaperProposition}}
\newtheorem{PaperCorollary}[paperresult]{Corollary}
\newenvironment{corollary}{\begin{PaperCorollary}}{\end{PaperCorollary}}
\begin{document}
{\small\noindent\textcolor{ink}{\textbf{Preprint}}\par}
\section{Introduction}

A detector must decide which photons to add together before it
discards their energy labels. The choice depends on what the
observer knows about the source. A change in brightness can mask
a change in composition. Even at a fixed brightness, two releases
of an atomic database can predict different line ratios for the
same plasma. Which distinctions should the instrument preserve?

The Fe\,XXV resonance line $w$ in the Perseus cluster illustrates
the problem. Hitomi measured suppression of the line in the core
and documented the sensitivity of inferred plasma properties to
atomic data \cite{hitomi,atomic}. With the X-Ray Imaging and
Spectroscopy Mission (XRISM), Meunier et al.\ found evidence for
cooler gas that persisted when they omitted the energy band around
$w$. Fitting separate $w$ components required a constraint on their
relative fluxes \cite[Section~3.3.3]{meunier}. Resonant scattering
itself can enhance the wings \cite{heinrich}. Detecting cooler gas and
quantifying its contribution to $w$ are distinct questions. Emission
accompanying $w$ offers a way to test that contribution.

We ask whether the transmitted $w$ line from designated cooler
gas contributes at least one fifth of the expected sky counts in
the peak after energy redistribution. Archival observations supply
the time intervals for a prospective test of this fraction.

\paragraph{One decision across a family of spectra.}
Call the two families cold and hot. A single rule must exclude
the cold claim with probability at most $\alpha$ in every cold
state and at least $\gamma$ in every hot state. The hot family is
a specified competing prediction. Each family allows uncertainty in
illumination and atomic data, and the nuisance parameters may differ
between states. We fix the rule before exposure and call its smallest
rejection probability over hot states, interpreted as an infimum,
its \emph{guaranteed power}.

\paragraph{How atomic data change the choice of channels.}
Suppose the instrument stores a companion count and a total over
all 44 peak channels. An observer who knows which AtomDB release
applies can choose a threshold for that release. At a 5\% false
exclusion limit, the resulting power exceeds 82.80\% for release
3.1.3 and 88.06\% for release 3.0.9
(Section~\ref{sec:external}). When the release is unknown, a single rule must work across both
releases. We construct a cold spectrum under 3.1.3 and a hot
spectrum under 3.0.9 whose pooled counts are so similar that every
whole-window rule has guaranteed power below 78.65\%.

The observer can instead change which photons enter the second
counter. Keeping 20 selected channels alongside the companion
count gives a single rule with power above 84.25\% for every
admissible hot spectrum (Theorem~\ref{thm:exposure}). All three
comparisons use the same 850~ks schedule and fixed-width model.
Thus either independent knowledge of the release or a change in
the stored channels brings the 80\% target within reach. How much
of this distinction survives if the instrument stores a single
signed sum?

\paragraph{Earlier work on spectral compression and testing.}
Hardness ratios, binning and the loss of information from aggregation
have been studied through posterior inference, approximation error
and Fisher information \cite{park,kaastra,clarkson}. Stewart
\cite{stewart} compared separate and combined bands for detecting
sources. Dupourqu\'e and Barret \cite{dupourque} used local features
of line complexes to compress high-resolution spectra.
For two Poisson counts, conditioning on their total gives a classical
binomial test \cite{pw,lehmann}. Exact unconditional procedures also
use information about the total \cite{kt,shan}. We characterize
the optimal allocation of rejection probability across totals when
the null boundary is attainable in closure. For the instrument
comparison, we give a feasible rule for the selected channels and
bound the power of every pooled-count rule.

Affine detectors yield exponential risk bounds for composite Poisson
models \cite{gold,juditsky}. Photon searches have derived likelihood
weights, evaluated compound Poisson laws and quantified false alarms
for linear statistics \cite{geringer,ofek,soumagnac}. Signed excesses
and count differences are established techniques \cite{li,mondin}.
For disjoint compact convex sets of positive label distributions,
additive likelihood scores already enjoy exponential bounds at
fixed sample size \cite{brand}. A score can be accumulated without
storing that size separately. Our central question is the converse.
Once a particular integer sum has been stored, what is the largest
power \emph{any} rule on that integer can guarantee?

\paragraph{Unknown scale and the role of the lattice.}
Zhang, Razaviyayn and Tse \cite[Theorem~3]{zhang} proved a one-sided
maximin sign result for heterogeneous paired Gaussian data. Their
discussion uses a prior nearly uniform on the logarithm of scale.
An exact integer poses a further problem. A test may use residues
that disappear in a continuous approximation. Work on observations
across time scales and discrete central limit theorems
\cite{duval,local} illuminates this distinction.

We mix brightness with an exponential law. Geometric stopping and
discrete Laplace laws have a classical theory \cite{greenwood,disclap}.
Related approximation results concern nonnegative integer sums with
overlapping consecutive masses \cite[Theorem~3.2]{pekoz} and
centered sums with a continuous Laplace limit \cite[Theorem~1.1]{gaunt}.
For a fixed shape, discretized normal approximation
\cite[Corollary~2.1]{fang} and Brownian motion at an exponential
time \cite{reed,beare} suggest another route via rounding.
Gr\"ubel \cite{grubel} compared harmonic renewal sequences on the
integers with those of the positive unit step and the simple symmetric
walk. Section~S5 shows how this comparison also gives our upper
bound by mixing over log brightness. Our direct proof tunes an
exponential clock separately for each representative shape to
obtain two common probability laws. Attaining the bound requires
rules that work uniformly over each fixed pair of families,
including shapes with zero drift.

Monotone tests can lose power in sequential tests
\cite[Example~4.1]{brown}, sign testing \cite{saikali} and partial
conjunction problems \cite[Theorem~3.6]{wangowen}. In the example
of Proposition~\ref{prop:nonmon}, the best monotone test and the
best unrestricted test on the same integer have the same limiting
power. The gap to that limit is larger by a factor of order $\log L$
under monotonicity, where $L$ is the minimum alternative brightness.

\paragraph{How the theorem enters the instrument design.}
A guarantee for a physical family must hold on every pair of
admissible brightness rays. In our example, with companion count
$N_A$ and whole-peak count $N_W$, two such rays give the score
$7N_W-67N_A$ the same drift sign. Theorem~\ref{thm:sign} caps
guaranteed power at size at every finite brightness floor on these
rays. Selecting 20 of the 44 peak channels gives a count $N_V$
for which $7N_V-67N_A$ has strictly separated drifts after
normalization by the positive total mean. The rejection probability in the empty cold state is zero. To establish a decision at a specified
exposure, we translate a constraint on line
emission into bounds on proportions and photon yield. This yields
a positive certificate for the selected channels and, using two
attainable spectra, an upper bound for every rule on $(N_A,N_W)$.
The comparison separates the choice of report from the amount
of light available.

\section{Materials and Methods}
We compare terminal observations on the same set of physical
states. For a fixed size we maximize the infimum of power.
A constructive lower bound requires a rule valid on the full
model. For an upper bound it suffices to find a subset of the
states on which every rule satisfies that bound.

For one sum the upper bound uses mixtures over brightness on a
finite set of representative rays. The attaining rules use uniform
tail estimates on the shape families. At fixed exposure we propagate
the spectral constraints through nonnegative response mixtures,
then condition on the total in two reported windows. The reverse
comparison uses an experiment that can generate the pooled counts
on a specific pair of spectra. Section~\ref{sec:spectral-design}
and Supplementary Sections~S1--S4 specify the data products,
screening, normalization and numerical procedures.

\paragraph{Verification.}
Lean 4.19.0 checks selected mathematical implications. The proof
index locates each declaration, whose statement gives its hypotheses.
Separate calculations reconstruct the response and bound numerical
errors. The design guarantees use the stated calibration
and arrival models. The accompanying materials provide the verification
code and software versions.

\medskip\noindent AI disclosure. Codex assisted with lean 4 computation checks, literature searches and manuscript Paraphrasing.

\section{Results}
\subsection{Which single sums can retain a decision?}
\label{sec:drift}

A photon may add a positive or negative integer to one accumulator,
or leave it unchanged. A fixed table may also draw the update
independently for each photon. The device reports the final sum
alone. We study exact addition with unlimited range. The cost here
is the number of accumulators and the allowed size of an update.
For example, two bands with opposite signs share one accumulator.

Let $\mathcal K\subset\mathbb Z\setminus\{0\}$ be finite. Independent
marking of a Poisson process gives
\[
 S_t=\sum_{k\in\mathcal K} k Z_k,\qquad
 Z_k\ \text{independent},\quad Z_k\sim{\rm Pois}(t\lambda_k).
\]
A shape $\lambda$ specifies the per-unit rates of the nonzero increments.
Define its drift and variance rate by
$b=\sum k\lambda_k$ and $v=\sum k^2\lambda_k$.
The shape sets $\mathcal C,\mathcal H$ are nonempty compact subsets
of the nonnegative orthant. Assume $v>0$ and the same greatest
common divisor of $|k|$ over the active increments
$\{k:\lambda_k>0\}$ for all shapes. The shape is unknown. Under
the null, brightness $t$ ranges over $(0,\infty)$. Under the
alternative it ranges over $[L,\infty)$ for a known $L>0$.
A test $\phi:\mathbb Z\to[0,1]$ rejects with probability
$\phi(S_t)$. For a fixed level $\alpha$ define
\[
 \mathcal T_\alpha=
 \Bigl\{\phi:\sup_{\lambda\in\mathcal C,\,t>0}
                  \mathbb E_{\lambda,t}\phi(S_t)\le\alpha\Bigr\},
 \qquad
 V(L)=\sup_{\phi\in\mathcal T_\alpha}
      \inf_{\lambda\in\mathcal H,\,t\ge L}\mathbb E_{\lambda,t}\phi(S_t).
\]
The same function of the integer must serve every shape and brightness.

\begin{theorem}[The decision retained by an integer sum]\label{thm:sign}
Fix $0<\alpha<1$.
Let $C,H\subset\{-,0,+\}$ contain exactly the drift signs present in
$\mathcal C,\mathcal H$, respectively. Put $r_\pm(u)=u_\pm$ and
$r_0(u)=(u_-+u_+)/2$. Then
\begin{equation}\label{eq:twoaction}
 \lim_{L\to\infty} V(L)=
 \max_{\substack{u\in[0,1]^2\\ r_s(u)\le\alpha\ (s\in C)}}
 \min_{s\in H}r_s(u).
\end{equation}
The right side bounds $V(L)$ from above for every finite $L$.
For each sufficiently large $L$, a test with one cutoff and a
constant rejection probability on each side comes within
$O((\log L)/\sqrt L)$ of the bound. The cutoff and probabilities
may depend on $L$. The families, increments and
level are fixed as $L$ varies. The rates are uniform over shapes
within these families.
\end{theorem}

In the two-outcome decision on the right, $u_-$ and $u_+$ specify
the probabilities of rejection. A nonzero drift reports its sign
and a zero drift reports a fair sign. The reduction is an equality
of limiting worst-case values. Individual states of like sign may
still have very different laws. Table~\ref{tab:readout-drift}
lists all possibilities up to reversal of the increments.
\begin{table}[htbp]
\centering\caption{Limiting worst-case power for drift signs after orientation of the sum, with a numerical example at 5\% size.}\label{tab:readout-drift}
\begin{tabular}{@{}cccc@{}}
\toprule
$C$ & $H$ & Limiting power & $\alpha=0.05$\\
\midrule
$\{-\}$ & $\{+\}$ & $1$ & $1$\\
$\{0\}$ or $\{-,0\}$ & $\{+\}$ & $\min(2\alpha,1)$ & $0.10$\\
$\{-\}$ & $\{0\}$ or $\{0,+\}$ & $(1+\alpha)/2$ & $0.525$\\
\multicolumn{2}{c}{All remaining pairs} & $\alpha$ & $0.05$\\
\bottomrule
\end{tabular}
\end{table}
A shared sign limits power to size. In the remaining disjoint cases
outside the first three rows one family reports a fair sign and the
other permits both deterministic signs. The same bound follows by
averaging. The other entries follow by direct optimization.

\subsubsection{A common law for each drift sign}

A test can use exact residues even when the standardized sum is
close to a Gaussian. We compare laws on the lattice itself. The
exponential clock below is a prior on brightness used only in the
proof. Its realization is hidden.

\begin{lemma}[Two common reference laws]\label{lem:log}
Discard jumps whose rates vanish throughout both families.
Divide the remaining jumps by the common divisor and recompute $b,v$.
For $s=\pm1$ let $G_s$ give mass $(1-r)r^j$ to $sj$ for $j\ge0$,
where $r=n/(n+1)$ and $n$ is a positive integer. For any fixed
shape let $R$ be the law of the rescaled sum when $t$ is exponential
with rate $q$. Then, as $n\to\infty$,
\[
 \begin{array}{ll}
 b\ne0,\quad q=|b|/n&
 d_{\rm TV}(R,G_{\operatorname{sign} b})\longrightarrow0,\\[2pt]
 b=0,\quad q=v/[2n(n+1)]&
 d_{\rm TV}(R,(G_++G_-)/2)\longrightarrow0 .
 \end{array}
\]
Here $d_{\rm TV}$ is the supremum of absolute differences of event
probabilities, equal to half the $\ell^1$ distance between masses.
\end{lemma}

\begin{proof}
Use convolution of signed masses on $\mathbb Z$. Put $I=\delta_0$,
$\Delta=\delta_1-I$ and $A=\sum_k\lambda_k(\delta_k-I)$.
The mixed law $R$ satisfies $(qI-A)*R=qI$. Indeed, in a race of
independent clocks the clock of rate $q$ stops the experiment and
each clock of rate $\lambda_k$ adds $k$ and starts it afresh.

For $b\ne0$ take $s=\operatorname{sign}b$, $m=1$ and
$A_*=|b|(\delta_s-I)$. For $b=0$ take $m=2$ and
$A_*=(v/2)(\delta_1+\delta_{-1}-2I)$.
The comparison equation $(qI-A_*)*R_*=qI$ holds for $R_*=G_s$
in the first case. In the second it holds for
\[
 R_*=G_+*G_-,\qquad R_*(j)=\frac{1-r}{1+r}r^{|j|}.
\]
To check this, multiply $(I-r\delta_1)$ by $(I-r\delta_{-1})$
and use $q=(v/2)(1-r)^2/r$. The variation distance to the fair
mixture is $r(1-r)/(1+r)$, the discrepancy at zero.

The moments of $A-A_*$ through degree $m$ vanish. Its Laurent
polynomial has a zero of order at least $m+1$ at one, so
$A-A_*=\Delta^{*(m+1)}*B$ for a fixed finitely supported signed
mass $B$. Also $A_*$ is a translate of $c\Delta^{*m}$ with
$|c|=|b|$ or $v/2$, respectively. Thus
$\|\Delta^{*m}*R_*\|_1\le2q/|c|$. The two equations give
\[
 R-R_*=q^{-1}R*(A-A_*)*R_*,
 \qquad
 \|R-R_*\|_1\le\frac{2\|B\|_1}{|c|}\|\Delta*R\|_1.
\]
For each active $k$, shifting its Poisson count by one costs
$\mathbb E|1-Z_k/(t\lambda_k)|\le(t\lambda_k)^{-1/2}$
in $\ell^1$ at fixed $t$. The independent remaining contributions
act by convolution, a contraction in $\ell^1$. Averaging gives
$\|(\delta_k-I)*R\|_1\le\sqrt{\pi q/\lambda_k}$.
An integer combination of the active jumps equals one. Telescoping
those shifts gives $\|\Delta*R\|_1=O(\sqrt q)$.
\end{proof}

\subsubsection{From the two signs to attainable decisions}
\begin{proof}[Proof of Theorem~\ref{thm:sign}]
For a fixed test and $L$, choose a representative of each sign in
each family. In Lemma~\ref{lem:log} use the same $n$ with the
specified rate for each representative. If the test has guaranteed
power $\beta$, its mixed rejection probability on each hot
representative is at least $\beta e^{-qL}$ by nonnegativity.
The cold mixed rejection probabilities are at most $\alpha$.
Let $u_\pm(n)$ be its rejection probabilities under $G_\pm$,
rescaled to the original lattice. Along a convergent subsequence
the limit $u$ satisfies the constraints in \eqref{eq:twoaction}
and $r_s(u)\ge\beta$ for every $s\in H$. Only finitely many
fixed representatives enter this argument. Their mixing rates can
differ even when they share a sign, and the resulting comparisons
control all tests of the exact integer.

For the converse, let $W$ denote the right side of \eqref{eq:twoaction}.
We work with the original jumps. Put $J=\max_{k\in\mathcal K}|k|$,
$v_*=\min_{\mathcal C\cup\mathcal H}v>0$, $\sigma^2=tv$ and
$p_m=\Pr(S_t\ge m)$ for an integer $m\ge J$. The compound Poisson
Berry--Esseen bound \cite[Section~3.3, Theorem~2]{korolev} gives
\[
 \left|p_m-1+\Phi((m-tb)/\sigma)\right|
 \le \frac{0.3051\sum_k |k|^3\lambda_k}{v\sigma}
 \le \frac{0.3051J}{\sigma}
\]
with $\Phi$ the standard normal distribution function. To see the
constant, take a Poisson count of mean $2t\sum_k\lambda_k$
and give a jump probability $1/2$ of being zero and probability
$\lambda_k/(2\sum_l\lambda_l)$ of being $k$. This preserves the
compound law and gives positive single-jump variance. Take the
left limit of the distribution function at $m$ to include $m$ in
the upper tail.

If $b\le0$, then $p_m\le1/2$ at every brightness. For
$z=(m-tb)/\sigma\ge1$ this follows from Cantelli's inequality.
For $0<z\le1$, integration of $1-x^2/2$ gives
$\Phi(z)-1/2\ge 5z/(6\sqrt{2\pi})>0.3051J/\sigma$.
For $b\ge0$ and $t\ge L$ the same approximation gives
\[
 p_m\ge \tfrac12-(m/\sqrt{2\pi}+0.3051J)/\sqrt{Lv_*}.
\]
On a compact family of strictly negative drifts there is a fixed
$\theta>0$ with $\kappa(\theta)=\sum_k\lambda_k(e^{\theta k}-1)\le0$,
so $p_m\le e^{-\theta m}$. For strictly positive drifts there are
$\eta,c>0$ with $\kappa(-\eta)\le-c$, so $1-p_m\le e^{\eta m-cL}$.
Both assertions follow by a uniform Taylor bound at zero.

The table follows by optimizing the two entries. A common sign
bounds power by size. If one family has both strict signs and the
other only zero, averaging gives the same bound. In these cases
the constant rule attains $W$. After reversal if necessary, the
remaining cases are as follows.
\begin{enumerate}
\item If the hot drifts are strictly positive and the cold drifts
strictly negative, reject at or above a fixed $m$ with
$e^{-\theta m}\le\alpha$. If the hot drifts are strictly positive
and the cold drifts are nonpositive and include zero, reject there
with probability $\min(2\alpha,1)$. The gap is exponentially small
in both cases.
\item If the cold drifts are strictly negative and the hot drifts
are nonnegative and include zero, then $W=(1+\alpha)/2$. Use
$m=\max(J,\lceil(\log L)/(2\theta)\rceil)$ and reject with probability
\[
 \frac{\alpha}{\alpha+(1-\alpha)L^{-1/2}}
 \left(\alpha+(1-\alpha)\mathbf1_{\{S_t\ge m\}}\right).
\]
The cold bound gives size at most $\alpha$ and the hot bound gives
power at least $W-O((\log L)/\sqrt L)$.
\end{enumerate}
\end{proof}

\subsubsection{When a second cutoff matters}
When a drift can vanish, reducing rejection everywhere to protect
against a rare upward fluctuation can be wasteful. One can pay for
the upper tail by reducing rejection only near the origin.

\begin{proposition}[The cost of monotonicity]\label{prop:nonmon}
Fix $0<\alpha<1$. Suppose $C=\{-\}$ and $0\in H\subseteq\{0,+\}$. Two fixed cutoffs
suffice for a gap $O(L^{-1/2})$ from $W=(1+\alpha)/2$. There is a
pair of finite shape sets for which the optimal gap has order
$L^{-1/2}$ over all tests and $(\log L)/\sqrt L$ over monotone
randomized tests. Monotonicity means that the final rejection
probability as a function of the sum is nondecreasing or nonincreasing.
\end{proposition}
\begin{proof}
Choose $\theta,d>0$ so that $\kappa'(\theta)\le-d$ throughout the
cold family. Put $B=[-2J,0]$ and $F(s)=e^{\theta s}\mathbf1_{\{s\ge-J\}}$.
Shifting one Poisson count in its mass function gives
\[
 \mathbb E[S_tF(S_t)]=t\mathbb E\sum_k k\lambda_k F(S_t+k).
\]
The sum on the right is zero below $B$, bounded above by a fixed
$C$ in $B$, and at most $-de^{\theta S_t}$ above $B$. The left
side is bounded below by $-J\Pr(S_t\in B)$. For $t\ge1$ this bounds
$\mathbb E[e^{\theta S_t}\mathbf1_{\{S_t>0\}}]$ by
$(C+J)\Pr(S_t\in B)/d$. For $t<1$ use $\mathbb E e^{\theta S_t}\le1$
and the uniform positive lower bound on the probability of zero jumps.
Thus for some fixed $m\ge J$,
$(1-\alpha)p_m\le\alpha\Pr(S_t\in B)$ on the cold family.
Reject with probability $\alpha$ below $-2J$, zero on $[-2J,m)$
and one at or above $m$. The last inequality gives size control.
On the hot side let $D=[-2J,m)$. Subtracting the two distribution
bounds at its fixed endpoints gives $\Pr(S_t\in D)=O(L^{-1/2})$
uniformly for $t\ge L$. The rejection probability is
$\alpha+(1-\alpha)p_m-\alpha\Pr(S_t\in D)$.
Use $p_m\ge1/2-O(L^{-1/2})$ to obtain the asserted gap.

For sharpness take jumps $+1,-1$, cold rate pairs $(0,1),(1,2)$
and hot pair $(1,1)$. Write the hot sum as $P_t-Q_t$ for independent
unit-rate processes. Given $P_t=j$, a nonpositive sum occurs when
the $j$th arrival time $\tau_j$ of $Q$ is at most $t$ ($\tau_0=0$).
On $\{\tau_j\le t\}$, conditional on $P_t=j$ and $\tau_j$,
independent future increments of $Q$ give the sum law
$-\mathrm{Pois}(t-\tau_j)$. Its rejection probability is at most
$\alpha$ by the first cold shape, also at duration zero by continuity.
Thus $\mathbb E[\phi(S_t)\mathbf1_{\{S_t\le0\}}]\le
\alpha\Pr(S_t\le0)$. Bound rejection by one on the positive side
and use symmetry at $t=L$. The gap is at least
$(1-\alpha)\Pr(S_L=0)/2$. Fourier inversion gives
$\Pr(S_L=0)=\pi^{-1}\int_0^\pi e^{-2L(1-\cos u)}\,du
\asymp L^{-1/2}$ by two quadratic bounds on $1-\cos u$.

For a nondecreasing test $\phi$ we have $\phi(0)\le\alpha$.
Under the hot law its deficits relative to $\alpha$ on nonpositive
values and one on positive values are both nonnegative. Set
$j=\lfloor(\log L)/12\rfloor$. If $\phi(j)\le(1+\alpha)/2$,
the band $1,\ldots,j$ costs at least a constant times $j/\sqrt L$.
Indeed its probability at $t=L$ is
$\Phi((j+1)/\sqrt{2L})-\Phi(1/\sqrt{2L})+O(L^{-1/2})$ by the
same distribution bound. Otherwise, under the second cold shape at
$t=j$, exactly $j$ positive jumps and zero negative jumps have
probability at least $e^{-3j}$. The probability below $-10j$ is
at most $e^{-6j}$ by the exponential moment of $\mathrm{Pois}(2j)$.
Size control therefore implies
\[
 \alpha-\phi(-10j)\ge (1-\alpha)e^{-3j}/2-e^{-6j}.
\]
To obtain this inequality, bound rejection from below by
$\phi(-10j)$ on $S_j\ge-10j$ and by $\phi(j)$ on the specified
jump event, using $\phi(-10j)\le\alpha$. Under the hot law at
$t=L$, the probability at or below $-10j$ tends to one half and
$e^{-3j}\ge L^{-1/4}$. This gives an even larger deficit.
A nonincreasing test is bounded by $\alpha$ everywhere by sending
the first cold
duration to infinity. The preceding one-cutoff construction gives
the matching monotone upper bound on the gap.
\end{proof}

Together these arguments give a fixed rule for every row of
Table~\ref{tab:readout-drift}. The first two rows admit a fixed
cutoff with exponentially small gap. The third uses the two
cutoffs above. A constant rule suffices in the last row. Thus two
cutoffs always suffice for a gap $O(L^{-1/2})$, with all settings
independent of $L$. The example shows that this order is sharp
over the class of problems considered here.
\begin{corollary}[High guaranteed power]\label{cor:strict}
If $0<\alpha<1/2$ and $\max\{2\alpha,(1+\alpha)/2\}<\gamma<1$,
some finite $L$ permits power at least $\gamma$ exactly when, after
one possible sign reversal,
\[
 \max_{\lambda\in\mathcal C} b(\lambda)<0
       <\min_{\lambda\in\mathcal H} b(\lambda).
\]
A deterministic threshold then suffices.
\end{corollary}
\begin{proof}
The table and compactness give necessity. Bounded jumps and
the strict margins give $\theta,c>0$ with
$\sum_k\lambda_k(e^{\theta k}-1)\le0$ on $\mathcal C$ and
$\sum_k\lambda_k(e^{-\theta k}-1)\le-c$ on $\mathcal H$.
For rejection at $S_t\ge x$ the size is at most $e^{-\theta x}$
and the miss probability at most $e^{\theta x-cL}$. Choose
$x$ first and then $L$.
\end{proof}

The common divisor matters. If the only active increment is $D>1$
on the cold side and $1$ on the hot side, testing for a nonmultiple
of $D$ has size zero. Its power tends to $1-1/D$ as the hot scale
increases, since each nontrivial Fourier coefficient of a Poisson
law modulo $D$ tends to zero. Both drifts are positive.

\begin{corollary}[Choice of weights]\label{cor:weights}
Let $I$ be a nonempty finite channel set and let the two families
of per-unit channel intensities be nonempty compact subsets of
$(0,\infty)^I$. Some deterministic integer weights yield
a successful single sum at a finite $L$ in the risk range of
Corollary~\ref{cor:strict} if and only if the two convex hulls obtained
after dividing each vector by its own total are disjoint.
\end{corollary}
\begin{proof}
All-zero weights give identical reports. Every other choice has
a common active lattice span and positive variance rates. After a
possible sign reversal Corollary~\ref{cor:strict} gives a strict
linear separation of the normalized vectors and hence of their
convex hulls. Conversely, strictly separate the compact
hulls. Subtract the affine offset from each coefficient since the
coordinates sum to one. Rescale the resulting vector $c$ so that
$c\cdot x<0$ on the cold hull and $c\cdot x\ge 2$ on the hot hull.
Set $w_i=\lfloor c_i\rfloor$. Nonnegativity and unit total give
$c\cdot x-1\le w\cdot x\le c\cdot x$ on both hulls, so the integer
weights preserve strict separation.
\end{proof}

Compactness controls the scale of the unit intensities. For example,
take the singleton cold family $\{(1,2)\}$ and hot vectors
$\varepsilon(2,1)$ for $0<\varepsilon\le1$. Their normalized hulls
are distinct points. At every fixed floor the hot laws approach
the empty record as $\varepsilon\downarrow0$. Under the null that
same record occurs with probability approaching one as $t\downarrow0$.
Consequently the optimal guarantee is $\alpha$.

Strict positivity on common support ensures a common active lattice
for each nonzero choice of weights. To see why this matters, take
cold shapes $(1,0),(0,1)$ and hot shape $(1/2,1/2)$. The hulls
intersect. With weights 11 and 13, reject when both residues (modulo 11 and modulo 13)
are nonzero. The size is zero. Under the hot law the two independent
counts become uniform modulo 13 and 11, respectively, so the power
tends to $120/143>0.8$.

For two channels this criterion asks for disjoint intervals of
proportions after convexification. Reporting both counts permits
two-sided decisions as well. For
example, suppose the cold proportions are 0.1 and 0.9 and the hot
proportion is 0.5. Reject for an observed fraction in $(0.4,0.6)$
once the total reaches a prespecified minimum. Conditional binomial
tails make the size arbitrarily small by increasing that minimum.
Power then tends to one with the hot brightness. In the physical
example below, a bound on one line contribution supplies a one-sided
gap, so both types of readout can be studied together.

\subsection{Spectral model and observing design}
\label{sec:spectral-design}

For a planned independent exposure, the cold hypothesis comprises
the allowed mixtures in which the transmitted Fe\,XXV resonance
line \(w\) from the designated cold gas contributes at least one
fifth of the expected astrophysical counts in the main window \(W\).
We define this fraction after redistribution and time selection.
One fifth is a benchmark for testing a substantial contribution.
It sets the factor of five in the response inequalities below.
We fix the windows and decision rule before the prospective exposure.

\subsubsection{Exposure, response and reported counts}

We allocate 850~ks of good time before rigidity screening across the
positive-shift visit templates in Supplementary Table~S1.
The retained exposure is \(T\simeq787.851\)~ks. Archival time
intervals and spacecraft motion define the design. The source
intensity may vary with pixel and time. Supplementary Section~S1
specifies the response and time weights.

Let \(y\) be incident photon energy in the observer frame. We use 300
half-open bins \(I_j\) of width \(0.5\)~eV on \([6500,6650)\)~eV.
Energies and shifts below are in eV unless stated otherwise.
The exact edges define the integrals. For $j=1,\ldots,300$ the file
row has zero-based index $r=12999+j$ and the interval is
$[r/2,(r+1)/2)$. The single-precision area-file energy columns
identify the rows.
For projected observer velocity \(v_{\rm orb}\), positive towards the
source, set
\[
 d=6577.4\,v_{\rm orb}/c,\qquad
 \Delta=\frac{d}{1+d/6577.4},\qquad
 \tau=1-\Delta/6577.4 .
\]
For the hot prediction \(P\) and the designated cold templates \(C\),
we integrate the local spectrum over \(x\in\tau I_j\). This scales both
edges of the bin and conserves photon number. The design uses
\(0.35\le\Delta\le0.80\). The remaining sky emission \(S\) has a
separate range of total shifts specified below.

For a component \(F\) with local photon density \(f_{it}\) per unit
emission scale and nonnegative scale rate \(h_i(t)\) in pixel \(i\),
define the expected count in a pulse-invariant (PI) window \(B\) by
\[
 B(F)=\sum_i\int_{\mathcal T}h_i(t)
 \sum_{j=1}^{300}\mathcal A_j R_{it}(j,B)
 \left[\int_{\tau_{it}I_j}f_{it}(x)\,dx\right]dt .
\]
Here \(\mathcal T\) is the retained time set, \(\tau_{it}\) is the
component's energy scale factor, and \(\mathcal A_j\) is the reference
effective area in \(\mathrm{cm}^2\). With time in seconds,
$h_i(t)$ is the reference $w$-line photon flux of the component
before attenuation, in photons $\mathrm{cm}^{-2}\,\mathrm{s}^{-1}$.
Its time integral is a fluence. The formula defines the event intensity on the
full set of observable marks by restricting the integral to any
measurable set of pixels and times and choosing any PI subset $B$.
We use the 34 XRISM/Resolve high-resolution primary
(Hp) pixel responses for pixel IDs 0--35 excluding 12 and 27.
At each pixel and time we use the whole redistribution matrix
\[
 R_{it}=(1-\theta_{it})R_i^{\rm L}+\theta_{it}R_i^{\rm X},
 \qquad 0\le\theta_{it}\le1 .
\]
The same coefficient applies to all components, incident energies
and output windows there. The X matrix includes the nominal electron
loss continuum, which the L matrix omits. Both use the same reference
area.

The \href{https://heasarc.gsfc.nasa.gov/docs/xrism/proposals/responses.html}{reference area}
describes a uniformly emitting disc of radius 5 arcmin centred on
the aim point. We fix this area and vary the allocation of flux
across pixels. At positive total rate $h(t)$ write
$h_i(t)=h(t)p_i(t)$ with $\sum_i p_i(t)=1$. This idealization
includes concentration on one pixel. Its relevance to a particular
target depends on the target morphology, the spatial response and
the event grades. A guarantee uniform over these allocations also
holds on a restricted set. A pair of spectra used to rule out a
decision must itself satisfy the restriction.

\begin{figure}[htbp]
\centering
\setlength{\unitlength}{0.90pt}
\begin{picture}(424,98)
\put(0,80){\makebox(61,11)[l]{\small Whole $W$}}
\put(64,80){\color{ink}\rule{316.8pt}{9pt}}
\put(0,56){\makebox(61,11)[l]{\small Selected $V$}}
\put(64,56){\color[gray]{0.90}\rule{316.8pt}{9pt}}
\put(112,56){\color{link}\rule{86.4pt}{9pt}}
\put(296,56){\color{link}\rule{57.6pt}{9pt}}
\linethickness{1pt}\multiput(64,51)(8,0){45}{\line(0,-1){3}}
\put(64,44){\makebox(0,0)[t]{\scriptsize 13146}}
\put(112,44){\makebox(0,0)[t]{\scriptsize 13152}}
\put(208,44){\makebox(0,0)[t]{\scriptsize 13164}}
\put(296,44){\makebox(0,0)[t]{\scriptsize 13175}}
\put(360,44){\makebox(0,0)[t]{\scriptsize 13183}}
\put(416,44){\makebox(0,0)[t]{\scriptsize 13190}}
\put(240,10){\makebox(0,0){\small PI channel boundaries}}
\end{picture}
\caption{Two ways to spend the second counter. Each tick interval
is one PI channel. The selected report combines 12 and 8 channels
in one count. Both reports also include the same companion window
$A$ below the plotted range.}
\label{fig:windows}\end{figure}
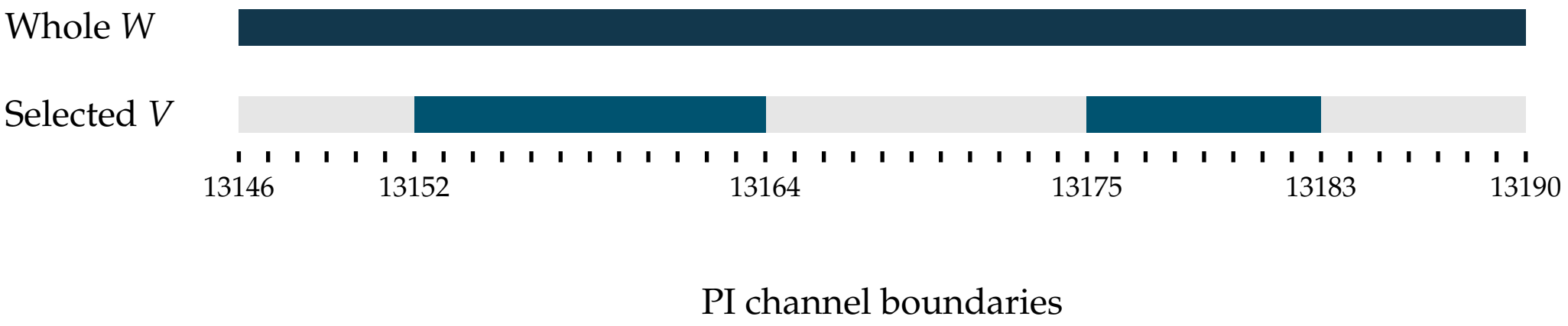

The PI limits are inclusive. The low-energy window \(A\), main window
\(W\) and selected part \(V\) of the main window are
\[
 \begin{aligned}
 A&=[13015,13024],\qquad W=[13146,13189],\\
 V&=[13152,13163]\cup[13175,13182]\subset W .
 \end{aligned}
\]
A contrast between the model spectra near $6510$~eV motivated the
companion band $A$. Its count includes every contribution in the
band, including continuum and background. At the end of the exposure
the instrument reports $(N_A,N_W)$ or $(N_A,N_V)$, summing the
two intervals of $V$ into a single count. For each fixed physical state the baseline model uses a
Poisson process of accepted Hp events with deterministic, nonnegative,
integrable intensity on time, pixel and PI. Sections~S6 and S7 of
the supplement analyze isolation of raw triggers separately.
For \(B=V\) or \(W\), a randomized test \(\varphi\) therefore has
rejection probability
\[
 \sum_{m,n\ge0}\varphi(m,n)\,\pi_{\mu_A}(m)\pi_{\mu_B}(n),
 \qquad \mu_B=\mathrm{E}N_B ,
\]
where \(\pi_u\) denotes the Poisson mass function of mean \(u\),
including the point mass at zero for \(u=0\).
The factorization holds within each report because \(A\cap W\) is
empty. Rates, widths, shifts, transmission factors and response
weights are measurable. We allow nonnegative measurable mixing kernels
with finite integrated accepted intensities, including the hydrogen
and helium term as $Z$ approaches zero. Nonnegativity allows us to
interchange the component and exposure integrals. A joint record consists
of independent counts on $A,V,W\setminus V$ with
$N_W=N_V+N_{W\setminus V}$. The reports share photons since \(V\subset W\) (Figure~\ref{fig:windows}).

\subsubsection{Emission templates}

Each physical state uses one release of the
\href{https://www.atomdb.org/download.php}{AtomDB} collisional
ionization equilibrium tables, either 3.0.9 or 3.1.3, for all its
components, lines and continua. A single decision rule for each
report must work for both releases. The release and the illumination
pattern are unknown and may differ between the two states being
compared.

We take the individual lines and the two tabulated curves
(\texttt{Continuum} and \texttt{Pseudo}) on the rest-frame interval
\([6550,6850]\). We interpolate each curve linearly in energy and set
the input outside this interval to zero before broadening.
Let \(E_0\) be the rest energy of \(w\), and set \(s_j=E_j/E_0\)
for a line of rest energy \(E_j\). Each line has centre \(b s_j\)
and a unit-integral Voigt profile. Its Gaussian standard deviation
is given in Table~\ref{tab:emission-profiles}. The Lorentzian
half-width at half-maximum is \(0.15\) for \(w\), \(0.05\) for
other Fe\,XXV lines and \(0.10\) for the remaining lines. We map
both curves from rest energy \(u\) to \(x=bu/E_0\), conserving their
integrals, and convolve each with the indicated Gaussian.

\begin{table}[htbp]
\centering
\caption{Local profiles before instrumental redistribution. Temperature
indices start at zero. The centre parameter \(b\) and all standard
deviations are in eV. The last column applies to both curves.}
\label{tab:emission-profiles}
\small
\begin{tabular}{@{}llrrrr@{}}
\toprule
Component & Indices & \(b\) & \(\sigma_w\) & \(\sigma_{j\ne w}\) & \(\sigma_{\rm cont}\)\\
\midrule
Hot \(P\) & 146 & 6584.58 & 4.10 & \(4s_j\) & 4.00\\
Cold \(C\) & 134, 135, 137 & 6582.25 & 8.80 & \(8.8s_j\) & 8.80\\
Residual \(S\) & 140--160 & 6584.58 & 3.60 & \(3.6s_j\) & 3.60\\
\bottomrule
\end{tabular}
\end{table}

Let \(e_w,e_z\) be the tabulated photon emissivities for the Fe\,XXV
transitions \(7\to1\) and \(2\to1\), respectively. Per unit scale
include \(w\) once, with reference amplitude one. Divide the other
emissivities by \(2.30e_z\) for \(P\) and by \(e_w\) for \(C\)
and \(S\). All metals have a common abundance multiplier \(Z\)
relative to \href{https://www.sciencedirect.com/science/article/pii/001670378990286X}{Anders
and Grevesse (1989)}. We set \(Z=0.5\) for \(P,C\) and allow
\(0<Z\le0.5\) for each residual component. Hydrogen and helium
retain their tabulated abundances, so their normalized contributions
carry an additional factor \(1/Z\). In \(P\) we add a constant local
density of \(0.002\) per eV per unit scale, integrated over each
transformed bin. The line ratio \(w/z=2.30\) in \(P\), the widths
and common velocity within each component are model inputs.

\subsubsection{Physical states and the companion window}

For each optically thin cold template let \(C_w\) denote its
resonance line. Use \(C-C_w+\chi C_w\) with \(0\le\chi\le1\).
Transmission changes only the line amplitude. The family describes
attenuation with fixed profile and fixed normalization of the
other emission. The only designated $w$ photons are those transmitted
from these templates. Let \(C_{\rm out}\) be the sum of these components and \(U\)
the contribution of their transmitted resonance lines to \(W\).
With instrumental background \(I\), the cold states satisfy
\[
 \begin{aligned}
 W_{\rm sky}&=W(C_{\rm out})+W(S),\\
 U&\ge0.20 W_{\rm sky},\qquad W(I)\le0.001W_{\rm sky}.
 \end{aligned}
\]
We interpret \(U/W_{\rm sky}\) as a fraction when
\(W_{\rm sky}>0\). The instrumental contribution \(A(I)\) may be any
finite nonnegative amount.

The residual sky spectrum \(S\) is a nonnegative mixture of the
listed nodes (approximately \(2.725\)--\(8.617\)~keV). Interpolation
by mixing adjacent templates is allowed. Each component may have
its own transmission fraction $\chi_S\in[0,1]$ for \(w\) and its own dilation
\[
 \tau_{it}=1-\ell/6584.58,\qquad -8.25\le\ell\le8.25 .
\]
This range already includes observer motion. Strengths and dilations
may vary by component, time and pixel. All lines and both curves in
one component share a dilation. The listed lines and continua
exhaust the residual family. The model treats scattering as a loss
from the line of sight and sets any separately scattered-in line
component to zero.

For the hot states let $H=\sum_i\int_{\mathcal T} h_i^P(t)\,dt$
be the integrated scale of the reference $P$ spectrum. Here $h_i^P$
is the coefficient multiplying that spectrum in the response
integral. Write $E$ for additional sky and instrumental emission. Require
\[
 \begin{aligned}
 H&\ge642(0.96)\,T/T_0,\qquad T_0\simeq357.22821319~\mathrm{ks},\\
 E&\ge0,\qquad A(E)\le0.00025W(P).
 \end{aligned}
\]
All constraints refer to totals over the retained exposure and all
pixels. We assume a reference fluence of 642 photons $\mathrm{cm}^{-2}$
over $T_0$ and allow a $4\%$ reduction in the mean rate. The ratio $T/T_0$ uses
the same time units in numerator and denominator. For example,
$W(P)=37700$ permits at most $9.425$ extra expected counts in $A$.
This budget and the emission floor are inputs to the experiment.

The incident grid and the reported PI windows refer to different
stages of the observation. An application must account for leakage
from incident energies outside the grid in an explicit error
budget, an allowed component satisfying its constraints, or a
recalculated response. Extra sky photons in $W$ enter the denominator
of the cold fraction.

We selected the two intervals in \(V\) by asking how much low-energy
emission must accompany a contribution to the iron peak. For
\(q=0.1071\), \(r=0.0244\) and single-channel expectations \(B_j\)
in \(W\), we sought nonnegative weights giving a large separation
from the hot spectrum subject to
\[
 \begin{aligned}
 D_\omega&=A+rW-\sum_{j\in W}\omega_jB_j,\\
 D_\omega(S)&\ge0,\qquad
 D_\omega(C)\ge5(r+0.001q)W(C_w).
 \end{aligned}
\]
We simplified the weights to \(q\) on \(V\) and zero elsewhere and
checked the resulting functional \(D=A+rW-qV\) on the templates.
For example, \(V(S)=W(S)/2\) requires \(A(S)\ge0.02915W(S)\).
The proof uses the expected main-window contribution without
requiring a third counter. Replacing the template family by all
nonnegative spectra with \(D(S)\ge0\) defines a separate, larger
model.

\subsection{From a choice of channels to a test at fixed exposure}
\label{sec:design}

The main window enters the definition of the cold fraction even when
its count is discarded. We first show how to use that fraction to
bound the ratio of the two reported means. We then ask which tests
are possible at the available exposure.

\subsubsection{A certificate for a proposed window}

Fix a table $g\in[0,1]^d$ before observing the source. Each photon
in channel $j$ of the main window is retained independently with
probability $g_j$. A fixed subset of channels corresponds to a binary
table. The companion window $A$ is disjoint from the main window.
Write $X=N_A$ and $Y=N_g$ for the two independent Poisson counts,
with means $a,v$ including background.

Within one atomic data version, let a response row give the nonnegative
sky means $(A_i,B_i)$ in the companion window and the $d$ main
channels. Write $W_i=\sum_j B_{ij}$ and let $U_i\in[0,W_i]$ be the
designated line contribution to $W_i$, zero for a residual component.
Use $A,B,W,U$ for the corresponding totals under a nonnegative
mixture. The cold constraint is $U\ge\rho W$, with $0<\rho<1$.
Fix $\epsilon\ge0$. The background means $I_A,I_B$ are nonnegative and satisfy
$\sum_j I_{B,j}\le\epsilon W$. Thus $a=A+I_A$ and
$v=g\cdot(B+I_B)$. All mixtures have finite integrated means.

The design uses the mean count in the unreported peak twice.
It fixes the minimum contribution of the designated line and the
maximum contamination allowed in the selected channels. We want
one inequality involving only the two reported means. To obtain
it, subtract a nonnegative multiple of the excess designated
emission over its required minimum. The multiplier is useful
only if the remainder is nonnegative for every allowed response row.

The following reduction is a special case of the sparsity familiar
from moment constraints \cite{pinelis}. We include its proof to
identify the multiplier used to select energy channels.

\begin{lemma}[One or two rows suffice]
\label{lem:design-rows}
Fix $q>0$ and put
\[
 d_i=U_i-\rho W_i,\qquad
 e_i=A_i-q\bigl(g\cdot B_i+\epsilon W_i\|g\|_\infty\bigr).
\]
Suppose some $d_i>0$. In this lemma allow arbitrary nonnegative
mixtures within this version and arbitrary placement of the
instrumental budget. The following statements are equivalent.
\begin{enumerate}
\item Every admissible cold spectrum satisfies $a\ge qv$.
\item Each row with $d_i\ge0$ has $e_i\ge0$, and each pair with
      $d_i>0>d_j$ satisfies $-d_j e_i+d_i e_j\ge0$.
\item A single price $\lambda\ge0$ satisfies $e_i\ge\lambda d_i$
      for every row of this version.
\end{enumerate}
\end{lemma}

\begin{proof}
The smallest $a-qv$ for a given sky is obtained by taking $I_A=0$
and placing the entire budget in a channel maximizing $g_j$.
Apply the first statement to each feasible row and to the mixture
with weights $-d_j,d_i$, whose fraction constraint binds. Conversely,
the pair inequalities and the feasible rows give
\[
 \max\left\{0,\sup_{d_j<0} e_j/d_j\right\}
 \le \inf_{d_i>0} e_i/d_i .
\]
For an empty set of negative rows take the left side as zero. The right side is
finite, and any price in the interval works, including on rows with
$d_i=0$. Integrating the row inequalities gives
$a-qv\ge\lambda(U-\rho W)\ge0$.
\end{proof}

Under the lemma's assumptions the sharp ratio is the infimum of
$A/(g\cdot B+\epsilon W\|g\|_\infty)$ over the indicated single
rows and pairs with positive denominator, taken across versions.
The infimum over an empty set is $+\infty$.
For a nonempty binary window put $V=g\cdot B$ and
$r=\rho\lambda-\epsilon q$. The price condition on a row becomes
\[
 D=A+rW-qV\ \ge\ \frac{r+\epsilon q}{\rho}\,U,
 \qquad r\ge-\epsilon q .
\]
Thus the unreported $W$ supplies a constraint on the reported means.
The same $g,q$ must work across versions, but the price can differ.
Integration works for arbitrary integrable illumination, even if
all components share a response at each time and pixel.
For the converse, it suffices to approximate each tested mean pair
with positive denominator and the indicated background by admissible
means in its own version. Combining incompatible responses or
mutually exclusive versions can give a spurious counterexample.

\subsubsection{Allocating type I error across observed totals}

Let $N=X+Y$, $m=a+v$ and $p=a/m$ for $m>0$. Write $\pi_m(n)$ for
the Poisson mass and $f_{n,p}(k)$ for the binomial mass of $X=k$
given $N=n$. Fix $0<s<1$. At total $n$, fill the cells $k=0,\ldots,n$
in order of increasing $k$, randomizing at the last cell to give
rejection probability $x$ under $s$. Let $R_{n,p}(x)$ be the power
of this rule under $p$. In particular $R_{0,p}(x)=x$.

\begin{theorem}[Optimal test for a fixed table]
\label{thm:design-conditional}
Suppose every cold state with $m>0$ has $p\ge s$ and for each $m>0$
the law at $(m,s)$ belongs to the total variation closure of the cold
report laws. Suppose the hot family is nonempty and \emph{every}
hot state satisfies $m>0$ and $p<s$. Write $\mathcal H$ for the set of
all its pairs $(m,p)$. For $0<\alpha<1$ the largest worst-case power
of any randomized test of size at most $\alpha$ is
\begin{equation}
\label{eq:design-value}
\begin{aligned}
 &\max_{x\in[0,1]^{\mathbb N_0}}
 \ \inf_{(m,p)\in\mathcal H}\sum_{n\ge0}\pi_m(n)R_{n,p}(x_n)\\
 &\text{subject to}\quad
 \sum_{n\ge0}\pi_m(n)x_n\le\alpha\quad(m\ge0).
\end{aligned}
\end{equation}
An optimal rule uses the indicated lower tail at each total.
\end{theorem}

\begin{proof}
Given a feasible test, take $x_n$ to be its conditional rejection
probability under $s$. The closure hypothesis transfers the size
bound to every boundary mean, including zero by taking $m\downarrow0$.
At each $n$ the ratio $f_{n,p}(k)/f_{n,s}(k)$ is nonincreasing in
$k$ for every $p<s$. Moving rejection probability to lower cells
at fixed $s$-mass therefore improves or preserves power at every hot
state. For $p\ge s$, coupling the Bernoulli labels by common uniforms
shows that the new conditional rejection probability is at most
$x_n$. Thus every feasible sequence gives a valid test, including
at the empty record.

For each fixed $(m,p)$ the summands are continuous in the product
topology, since $R_{n,p}$ is piecewise linear and continuous. The
tail after $K$ is bounded uniformly in $x$ by $\Pr_m(N>K)$.
Consequently the constraints define a nonempty compact set and the
infimum of the continuous power functions is upper semicontinuous.
The maximum is attained even when brightness is unbounded.
\end{proof}

Equation~\eqref{eq:design-value} has an exact linear programming
form. Keep the size constraints and maximize $u$ over $x_n,u$ and
$z_{nk}$ in $[0,1]$, imposing
\[
 x_n=\sum_{k=0}^n f_{n,s}(k)z_{nk},\qquad
 u\le\sum_{n\ge0}\pi_m(n)\sum_{k=0}^n f_{n,p}(k)z_{nk}
 \quad ((m,p)\in\mathcal H).
\]
This program enforces size on the boundary $p=s$. To implement its
solution over the full cold family, replace each row $(z_{nk})_k$
by the lower-tail test of the same $s$-mass $x_n$. The proof gives
size control for all $p\ge s$ after this step. The optimization uses
the attainable pairs of brightness and composition, preserving the
dependence between the two.

\begin{lemma}[A missing boundary point is detectable in three totals]
\label{lem:design-closure}
For $0<\alpha<1$, every test of size at most $\alpha$ on the cold
family has rejection probability at most $\alpha$ at a given mean
pair $b$ if and only if the law at $b$ lies in its total variation
closure.
\end{lemma}

\begin{proof}
Bounded tests pass to the closure. Conversely, Poisson laws vary
continuously in total variation with their means, by coupling common
counts and adding independent increments. If the law at $b$ is
outside the closure, some ball of radius $h>0$ about $b$ misses all
cold mean pairs. Expand
\[
 h^2-\|(a,v)-b\|_2^2=\sum_{i+j\le2}c_{ij}a^iv^j .
\]
Start with the constant test $\alpha$. At $(X,Y)=(i,j)$ with
$i+j\le2$, add $t\,i!j!c_{ij}$ for a common $t>0$ small enough to
keep every value in $[0,1]$. The change in rejection probability is
$t e^{-a-v}(h^2-\|(a,v)-b\|_2^2)$, nonpositive on the cold family
and positive at $b$.
\end{proof}

This lemma concerns the validity of each size constraint for
\emph{all} feasible tests. A particular hot family could give the
same optimal value even after an extra constraint is imposed.

\subsubsection{The boundary for the iron-line model}

Let $s_*=\inf_{\mathrm{cold},\,m>0}a/m$. The fraction and background
constraints are homogeneous. Scale each member of a sequence
approaching $s_*$, including its instrumental background, to any
prescribed positive total mean. The resulting laws converge in total
variation to the boundary law at that mean. This argument takes
place within each spectrum's own version.

For the selected two intervals, the fixed-width response certificate
has a strictly positive margin $\delta$ in
$D\ge (r+\epsilon q+\delta)U/\rho$ for the designated component,
with $D\ge0$ for the residual sky and $r+\epsilon q\ge0$.
Hence $a-qv\ge\delta W$ and $v\le(1+\epsilon)W$, so
\[
 s_*\ \ge\ \frac{q+\delta/(1+\epsilon)}
                    {1+q+\delta/(1+\epsilon)}
 \ >\ \frac{q}{1+q}.
\]
To see that $s_*<1$, illuminate a hot template on the same pixels
and times as the cold example used for the whole window, with the
same response. The hot template gives $V>0$ by its yield and ratio
bounds. The transmitted cold line has positive mass in every true
energy bin, so the same nonnegative response gives it $V>0$ as well.
The hot ratio bound lies strictly below $q$, so
Theorem~\ref{thm:design-conditional} applies at $s_*$. Calibrating
at the smaller $q/(1+q)$ gives a conservative procedure. To see the
extra restriction directly, write $s_0$ for the displayed lower
bound on $s_*$. Perturb the constant test $\alpha$ by adding
$t s_0$ at $(X,Y)=(0,1)$ and subtracting $t(1-s_0)$ at $(1,0)$
for sufficiently small $t>0$. The change in rejection probability
is $tme^{-m}(s_0-p)$. It is nonpositive throughout the physical cold
family and positive at every $m>0$ on the conservative boundary.

\subsection{Which two counts suffice at 850 ks?}
\label{sec:endpoint}

For a report $E$ let $Q^E_\theta$ be its law in state $\theta$.
A test is a measurable function into $[0,1]$, interpreted as the
probability of excluding the cold class. Write $a_0(\phi)$ for the
supremum of this probability over cold states and $a_1(\phi)$ for
the infimum over hot states. The same rule must serve every state.

\begin{theorem}[Two reports on the same photons]
\label{thm:exposure}
Fix the 850~ks schedule, residual width $3.60$~eV and the
independent Poisson counts of Section~\ref{sec:spectral-design}.
The atomic release is unknown. Each terminal rule must work across
both releases and all admissible illuminations. Under the response
bounds below, a randomized test on $(N_A,N_V)$ has
$a_0<0.04796624$ and $a_1>0.84258393$. Every randomized test
on $(N_A,N_W)$ with $a_0\le0.05$ has $a_1<0.78646128$.
\end{theorem}

The selected peak uses 20 of the 44 channels. At the same
5\% false exclusion limit, the lower bound on its guaranteed power
exceeds the upper bound for the whole peak by more than 5.61 percentage
points. Pooling adds photons from 24 channels to the same counter.
A third counter for those photons would let an analyst recover
both reports by addition. The difference in power arises when
the instrument merges the two groups before reporting.

\subsubsection{A common criterion for both reports}
\label{sec:criterion}
For a countable report $E$ with all singletons measurable and two
nonempty classes, let $M_i$ range over finite mixtures of its laws
in class $i$, where $i=0$ denotes cold and $i=1$ hot. Define
\[
 G_E(\lambda;M_0,M_1)=
 \sum_y[M_1(y)-\lambda M_0(y)]_+ .
\]
For $0\le\alpha,\gamma\le1$, the smallest common relaxation
$e\ge0$ making size $\alpha+e$ and power $\gamma-e$ feasible is
\begin{equation}
 \sup_{\lambda\ge0,M_0,M_1}
 \frac{[\gamma-\lambda\alpha-G_E(\lambda;M_0,M_1)]_+}{1+\lambda}.
 \label{eq:slack}
\end{equation}
This is a form of classical minimax separation \cite{sion,dual}.
Here $G_E$ is the largest value of $M_1\phi-\lambda M_0\phi$ over
$0\le\phi\le1$. The mixtures average laws of the observations.
Averaging Poisson intensities before sampling generally gives a
different law.

To verify the formula, a feasible rule gives the corresponding
inequality for every mixture by maximizing the weighted difference
of expectations at each cell. Conversely, the space of all tests
is a compact cube in the topology of coordinatewise convergence.
Every expectation is continuous, by truncating its probability tail.
Infeasibility implies a conflict among finitely many closed constraints.
Separate the compact convex set of attainable rejection probabilities
on these states from the closed region with the desired bounds.
The unbounded directions of that region force coefficients $-u_j$
on cold and $v_k$ on hot coordinates with $u_j,v_k\ge0$.
The sum of the $v_k$ is positive by comparison with the zero test.
Divide by this sum and put $\lambda=\sum u_j/\sum v_k$.
Normalizing each set of weights gives the two mixtures, with
arbitrary $M_0$ if $\lambda=0$. Strict separation says
$G_E<\gamma-e-\lambda(\alpha+e)$, contradicting the proposed
value. This proof includes the boundary of feasibility.

The response inequalities below certify all these comparisons at
once by exhibiting a test. To refute feasibility we will need
just one state per class and one slope. That slope also quantifies
the cost of simulating the selected report from the pooled one.

\subsubsection{A rule valid over both releases}
To choose the channels, we first allowed the 44 coefficients in
$qV$ to vary between zero and $q$. We sought a large excess of
$qV$ over $A+0.00025W$ on hot predictions subject to the cold
and residual row inequalities in Section~\ref{sec:design}.
We simplified the candidate to two intervals. All guarantees
follow from checking that binary window directly against the
response family.

For this choice put $q=0.1071$, $r=0.0244$ and $D=A+rW-qV$.
If a residual spectrum $S$ puts half its peak counts in $V$, for
example, $D(S)\ge0$ forces a companion signal of at least
$0.02915 W(S)$. The numerical bounds are
\begin{align*}
 D(C)&\ge5(r+0.001q+\delta)W(C_w),\qquad \delta=0.000071386,\\
 D(C-C_w)&\ge0,\qquad D(S)\ge0 .
\end{align*}
For $C-C_w+\chi C_w=\chi C+(1-\chi)(C-C_w)$ the required right
side scales by $\chi$. The assumptions on $U$ and $W(I)$ then give
\[
 a-qv\ \ge\ 5(r+0.001q+\delta)U-rW_{\rm sky}-qW(I)
          \ \ge\ \delta W_{\rm sky}.
\]
Here $a,v$ denote the means in $A,V$ after including instrumental
counts. This bound uses $W_{\rm sky}$ in the proof while the test
itself uses only $N_A,N_V$.

For every unit hot response $P_1$ the input bounds are
\[
 A(P_1)+0.00025W(P_1)\le0.099980746V(P_1),\qquad
 A(P_1)+V(P_1)>13.75 .
\]
Integrate these inequalities with the illumination weights, use
the budget on $A(E)$, and add the nonnegative $V(E)$. This gives
$a\le0.099980746v$ and
\[
 \mu=a+v\ge642(0.96)(13.75)(787.850954900965)/357.23
             >18689.81 .
\]
Supplementary Sections~S1--S3 give the response calculation and
its error bounds. The lower endpoint for the retained time in ks
is important at the stated precision.

Let $M=N_A+N_V$ and $n=18200$. If $M<n$, retain the cold hypothesis.
Otherwise draw $n$ photons uniformly without replacement at the
end of the observation. The two counts suffice to generate the
number $K$ of selected photons from $A$, since
\[
 \Pr(K=j\mid N_A,N_V)=
 \binom{N_A}{j}\binom{N_V}{n-j}\big/\binom{M}{n}.
\]
Reject if $K\le1694$. At $\mu=0$ the rejection probability is zero. For $\mu>0$ and conditional on any $M\ge n$, put the
$M$ labels in an independent uniform random order. The Poisson
count laws then give independent Bernoulli labels with probability
$a/\mu$ of $A$. Taking the first $n$ in this permutation implements
the uniform subset. Taking them instead in time order could favor
particular illumination periods. If $v=0$ the sample, when available,
has $K=n$.

Let $B_j(x)=\Pr\{\mathrm{Bin}(n,x/(1+x))\le j\}$. This decreases
with the odds $x$ by coupling labels with common uniforms.
Rejection has probability $\Pr_\mu(M\ge n)B_{1694}(a/v)$ when
$v>0$, and zero when $v=0$. On the cold side
$B_{1694}(q)<0.04796623$. On the hot side
$B_{1694}(0.10005)>0.84388431$. For $\mu_0=18689.81$ and $k=18199$
the exponential moment bound gives
\[
 \Pr_\mu(M<n)\le\exp\{k-\mu_0+k\log(\mu_0/k)\}<0.00154094.
\]
Consequently power exceeds $(1-0.00154094)0.84388431>0.84258393$.
This proves the first assertion. Uniform subsampling gives a
simple feasible rule. Equation~\eqref{eq:design-value} allows a
separate allocation of the error budget at each total.

\subsubsection{An upper bound for every whole-window test}
\label{sec:reverse}
The construction in Supplementary Section~S1 gives a cold state
and a hot state in the same model, with independent counts in $A,W$.
Use the X response and set all extra contributions to zero. The hot state
uses release 3.0.9, node 146, pixel 1 of visit 101012010 at $0.381<d<0.42$.
The cold state uses release 3.1.3, nodes 137 and 152, pixel 30
of visit 103009010 at $0.6901<d<0.74$. Here $d$ is the projected
first-order energy shift in eV defined in Section~\ref{sec:spectral-design}.
The two time sets occupy fractions exceeding $0.1274$ and $0.1769$
of their respective retained times. Illuminate each uniformly.
Brackets average instantaneous yields per unit scale over the
selected times. The scales below are integrated amounts
(Supplementary Section~S1.4).
The hot normalization $37700/\langle W(P_1)\rangle$ exceeds
$1362.20$, above the required floor. On the cold side use scales
$h_C=7540/\langle W(C_w)\rangle$ and
$h_S=(37700-h_C\langle W(C)\rangle)/\langle W(S)\rangle$,
where brackets denote time averages. Both are positive by
$0<W(C)<5W(C_w)$ and $W(S)>0$, and $U=7540$.
Both states have $W$ mean 37700. Their $A$ means satisfy
\[
 1736.462=m_H<\mu_H<\mu_C<m_C=1839.76.
\]
A single count $X\sim\mathrm{Pois}(m_i)$ in state $i=C,H$ can generate
the entire whole-window report for this pair. Put
\[
 \xi=(\mu_C-\mu_H)/(m_C-m_H),\qquad b_*=\mu_H-\xi m_H .
\]
Then $0<\xi<1$ and $b_*>0$. Given $X$, independently thin with
probability $\xi$, add an independent $\mathrm{Pois}(b_*)$ count and
also draw an independent $\mathrm{Pois}(37700)$ for $W$. The first
output has mean $\xi m_i+b_*=\mu_i$. The joint law is correct in
both states. Thus a rule on the whole-window counts induces a
test in the single-count experiment with exactly the same rejection
probabilities on the pair.

Write $p_i,F_i$ for the mass and distribution function of $X$.
Since $p_H/p_C$ decreases, the Neyman--Pearson test
\cite{NP} rejects through 1768 and randomizes at 1769, where
$F_C(1768)<0.05<F_C(1769)$. With $\lambda_*=p_H(1769)/p_C(1769)$,
\[
 F_H(1768)+\lambda_*[0.05-F_C(1768)]<0.78646128,\qquad
 2.93173<\lambda_*<2.93174.
\]
The comparison is sufficiently close to warrant a check without
floating-point exponentials. For each rate $t$ divide the Poisson
masses by the mass at 1769 and use $(j+1)p(j+1)=t p(j)$.
Sum the two blocks 1257--1768 and 1769--2280 by integer products.
To bound the omitted tails, the downward ratio through 1257
and the upward ratio from 2281 are at most $5/6$. Thus the
mass strictly below 1257 is at most $5p(1257)$ and the mass
from 2281 onward is at most $6p(2281)$. These enclosures also
bound the total mass in the rescaled units, giving both displayed
comparisons after normalization.

Every whole-window rule can be applied to the simulated counts.
This proves the second assertion of Theorem~\ref{thm:exposure}.

\subsubsection{What the decision implies for reconstruction}
For any two reports define the directed deficiency by
\[
 \delta(E\to F)=\inf_L\sup_\theta\sup_B
      |(Q^E_\theta L)(B)-Q^F_\theta(B)|.
\]
Here $W$ and $V$ as arguments denote the reports $(N_A,N_W)$
and $(N_A,N_V)$. One randomized kernel $L$ must work for all states. The innermost
supremum is over measurable events. For any test $0\le\phi\le1$
the same error controls its expectation, by integration over level
sets \cite{blackwell,lecam}. For the preceding pair, every whole-window
rule $\phi$ satisfies
\[
 Q^W_H\phi-\lambda_*Q^W_C\phi
     \le0.78646128-0.05\lambda_*,
\]
by maximizing separately at each possible $X$. This pair violates
the zero-relaxation criterion \eqref{eq:slack} at $(0.05,0.80)$. Pulling the
selected-window rule back along any such kernel gives, even on
this two-state restriction,
\[
 \delta(W\to V)\ \ge\
 \frac{0.84258393-0.78646128+\lambda_*(0.05-0.04796624)}
      {1+\lambda_*}>0.0157907.
\]
The fraction decreases with $\lambda_*$, so the last comparison
uses the upper endpoint of its interval. The bound holds for every
kernel before taking the infimum.

\subsection{Simulation error and the minimum number of counters}

The lower bound on $\delta(W\to V)$ used one cold and one hot spectrum.
On these two states a simulator can ignore the input and sample
the equal mixture of the target laws $Q_1,Q_2$. Its error on any
event $B$ is $|Q_1(B)-Q_2(B)|/2\le1/2$ under either state.
On the full family the simulator must also distinguish spectra
\emph{within} the cold class. That can be arbitrarily costly
even though the scientific decision stays the same.

\begin{proposition}[Simulation over the full family]
Suppose the attainable cold mean vectors $(A,W,V)$ contain an open
ball in the positive orthant and each vector in the ball admits every
finite dilation $\Lambda\ge 1$. Each mean vector, including its
dilations, must be attained by one state giving both reports with
their stated within-report product Poisson laws. For the terminal
reports $(N_A,N_W)$
and $(N_A,N_V)$,
\[
  \delta(W\to V)=\delta(V\to W)=1 .
\]
\end{proposition}

\begin{proof}
Fix $A,W$ in the ball and choose $k\ge2$ distinct values $v_j$ of $V$
with minimum spacing $d>0$. Dilate all $k$ vectors by the same
$\Lambda$. The two counts in the source report are independent
Poisson variables with the same means across these states. Every
common simulation kernel therefore gives one output law. Under target
law $j$, the variable $N_V/\Lambda$ has mean $v_j$ and variance
$v_j/\Lambda$. The intervals of radius $d/3$ about the $v_j$ are
disjoint. The simulated law assigns probability at most $1/k$ to at
least one of the corresponding events. By Chebyshev's inequality the
worst error is at least
\[
  1-\frac{1}{k}-\frac{9\max_j v_j}{\Lambda d^2}.
\]
Let $\Lambda$ tend to infinity at fixed $k$, then let $k$ increase.
Fixing $A,V$ and varying $W$ gives the reverse direction.
\end{proof}

\paragraph{Checking the interior condition.}
Use pixel 30, response X, AtomDB 3.1.3 and the part of visit
103009010 with orbital displacement $0.6901<d<0.74$ eV, of positive
retained duration. Take zero background and three optically thin
components at half the AG89 abundances. The designated cold component
$C$ uses node 137. The two remaining components $F,G$ use node 151
with reference width $3.60$ eV and offsets $-2.55$ and $-0.05$ eV
before orbital motion. For offset $b_0$ the residual factor is
$(1-b_0/6584.58)(1-\Delta/6577.4)$, within the allowed range.
Let $M(t)$ have rows $A,W,V$ and columns $C,F,G$ of instantaneous
responses per unit emission.

The response inputs needed here are nonsingularity of $M(t)$,
positive entries in its $W$ row, and the bounds
\[
  0<W_t(P)<29,\qquad
  \bigl(5u(t)-1\bigr)W_t(P)>61.291,\qquad
  u(t)=\frac{W_t(C_w)}{W_t(C)} .
\]
These are the three-component response checks for
$\Delta\in[0.376,0.740]$ eV, restricted to the selected exposure.
The unit hot template $P$ serves only to express the bounds.
They imply $5u(t)>3$.

Averages of nonsingular matrices can be singular. Cover the
nonsingular matrices by countably many bounded open balls whose
closures consist of nonsingular matrices. Some ball has a preimage
of positive duration. Illuminate all three components uniformly on
that measurable subset and nowhere else. The average matrix lies in
the closure of the chosen ball. Divide each column by its average
$W$ entry. The normalized matrix remains invertible, and the cold
line fraction in its first column exceeds $3/5$. Indeed,
$5W_t(C_w)>3W_t(C)$ pointwise. Integrate numerator and denominator
over the chosen subset before taking their ratio. The weighting
is by $W_t(C)$, even though the pointwise bound used $W_t(P)$.
At weights $(1/2,1/4,1/4)$ in units of expected $W$ counts, the
line fraction thus exceeds $3/10$. The three weights can vary
independently near this point while keeping the fraction above
$1/5$. Their linear image contains an open ball. Common dilation
preserves the fraction. The limiting argument uses the unbounded
range of emission at fixed exposure.

\subsubsection{How many counts must the instrument report?}

Consider a device that independently routes each event to at most
one counter, adding one, or discards it. Routing may depend on the
event's time, pixel and PI channel. Before exposure a
random variable $J$, independent of the physical state and the event
record, may select a routing table for the entire observation. The
terminal report consists of the counter totals and, optionally, $J$.
The state is fixed before the draw. Both risks average over the draw.

\begin{proposition}[Minimum number of counters]
For every such one-counter design in the stated model, the optimal
worst-case power at level $\alpha$ equals $\alpha$, even if $J$ is
reported. Two counters are necessary and sufficient for
$(\alpha,\gamma)=(0.05,0.80)$.
\end{proposition}

\begin{proof}
Use the cold spectrum of the pooling bound with zero background. Pair it
with a pure hot template at the minimum scale. The pooling
argument used a hot spectrum from 3.0.9. Here both inputs
use 3.1.3 and share the response, pixel and time profile.
Both give positive mass to every incident bin under illumination.
A PI mean then vanishes exactly when all its bin responses vanish.
Outside the illumination both intensities vanish. Their finite
measures $\nu_C,\nu_H$ on time, pixel and PI therefore have
the same null sets.
Both classes contain the corresponding ray $t\nu_i$ for all $t\ge1$.

Let $g_j(z)$ be the acceptance probability for mark $z$, jointly
measurable in $(j,z)$. Given $J=j$, independent thinning gives a
Poisson count with mean $t b_i(j)$, where
$b_i(j)=\int g_j\,d\nu_i$. The two $b_i(j)$ vanish together.
For a fixed table one can match positive means by increasing the
smaller one. With a public draw, such a choice could depend on $j$.

Instead, average each class over $t=e^R$ with $R$ uniform on
$[0,L]$ and independent of $J$. For a given $j$ with positive means,
the two log means are uniform on intervals of length $L$ displaced
by $\log(b_H(j)/b_C(j))$. Total variation contracts under the common
Poisson sampling kernel on log means. Averaging over $J$ bounds the
total variation distance between the two joint laws of the table
index and the count by
\[
  \eta_L=\mathbb E_J\min\!\left\{1,
      \frac{|\log(b_H(J)/b_C(J))|}{L}\right\},
\]
with integrand zero at simultaneous zeros. This bound follows by
integrating conditional event probabilities and covers continuous
table indices. For any level-$\alpha$ rule, its worst hot power is
at most its average hot power, hence at most $\alpha+\eta_L$.
Bounded convergence gives $\eta_L\to0$. Rejecting with constant
probability $\alpha$ attains the bound. The two disjoint counts
$N_A,N_V$ and the preceding terminal test attain the specified
target.
\end{proof}

The lower bound uses two admissible rays with unbounded brightness.
Supplementary Section~S5 extends the obstruction to nonnegative
integer jumps of finite mean. In that argument the harmonic
renewal identities \cite{ajr,stam} and the lattice renewal
theorem \cite{renewal} describe the count law for each table.
The statistical constraint is that the same brightness mixture
must work across the publicly randomized tables.
An independent brightness constraint can remove the two rays.
A separately reported event total or history-dependent routing
defines a different experiment. The next two sections examine
sensitivity to the spectral model and the effect of signed updates.

\subsection{Sensitivity to the width of the residual spectrum}
\label{sec:width}

We retain the 850\,ks schedule, the hot and designated cold templates,
and the contamination budgets. Each component of the residual spectrum
may now have a Gaussian standard deviation $\sigma$ anywhere in
$[3.30,3.60]$\,eV at the resonance line. The choice may vary with
temperature, time and pixel. The widths of the other lines scale with
their energies as $\sigma s_j$, and both continuum curves use the
same $\sigma$. Arbitrary nonnegative mixtures are allowed.
We use the tighter orbital bound $\Delta\in[0.376,0.740]$\,eV supplied
by the retained intervals of this schedule.

The same two counts $(N_A,N_V)$ suffice throughout this range. At the
end of the exposure, retain the cold hypothesis if $M=N_A+N_V<n$,
where $n=18200$. Otherwise draw a uniform sample of $n$ photons without
replacement and let $K$ count the photons from $A$. A single
hypergeometric draw given the two counts implements this step.
Each row of Table~\ref{tab:readout-width} gives one rule valid uniformly over the indicated model,
conditional on the response bounds used for that model.
\begin{table}[htbp]
\centering\caption{Uniform guarantees for two allowed ranges of residual width. The same selected channels are used in both rows.}\label{tab:readout-width}
\begin{tabular}{@{}lccc@{}}
\toprule
$\sigma$ (eV) & Reject if & Size & Power \\
\midrule
$3.60$       & $K\le1694$ & $<0.04796624$ & $>0.84258393$ \\
$[3.30,3.60]$ & $K\le1687$ & $<0.04949285$ & $>0.80981501$ \\
\bottomrule
\end{tabular}
\end{table}
The pair of spectra used to bound the power of $(N_A,N_W)$ remains
admissible. Its residual component has width $3.60$\,eV and both
illumination intervals satisfy the tighter orbital bound. Thus every
test of size at most $0.05$ based on $(N_A,N_W)$ still has worst-case
power below $0.78646128$. Any uniform simulation of $(N_A,N_V)$ from
$(N_A,N_W)$ must also work on this pair, so the earlier lower bound on
simulation error persists. Indeed, the original 1694 rule
still has its stated risks on those two states. Pulling it back on
this restriction gives $\delta(W\to V)>0.0157907$ even when the
rule loses size control elsewhere.

Here is the reduction to response inputs. Put $q=0.10658$,
$r=0.02476$, $\delta=0.000014333$ and $D=A+rW-qV$. As before,
$D(C)\ge5(r+0.001q+\delta)W(C_w)$, $D(C-C_w)\ge0$ and $D(S)\ge0$
suffice. In fact $a-qv\ge\delta W_{\rm sky}$. The hot inputs are
$a\le0.099905188v$ and unit yield at least $13.821081428$.
The same total-mean calculation gives $a+v\ge18689.81925429$.
The terminal sampling proof applies with cold odds $q$ and
hot bound $0.09992$. In particular the power is at least
\[
 B_{1687}(0.09992)
 \left(1-\exp\{-m+n+n\log(m/n)\}\right)>0.80981501,
 \qquad m=18689.81925429.
\]
Supplementary Section~S2 proves these bounds over the whole width
interval and gives a cold spectrum for which the original rule at
1694 rejects with probability above $0.05377$. The same channels
work over the wider family once the threshold is recalibrated.

\subsection{A finite exposure certificate for one signed sum}
\label{sec:score}

The two counts suggest a single integer update. Write $a=\mathbb E N_A$,
$v=\mathbb E N_V$ and $p=a/(a+v)$ at positive total mean. For
positive integers $c,d$,
\[
 \frac{\mathbb E[d N_V-c N_A]}{a+v}
   =d-(c+d)p
   =\frac{c}{a+v}\bigl[(d/c)v-a\bigr].
\]
Thus the odds bound used for sampling is also a separation condition
for the mean of the signed sum. Choose $d/c$ strictly between the
upper hot and lower cold odds. For both width specifications,
\[
  0.099980746<7/67<0.10658.
\]
The fixed-width calculation uses the tight bound $0.099980746$
including contamination. The bound $0.10005$ sufficed for the
sampling test. Here the sign determines a choice of weights. The
margin in the odds and the lower bound on total yield determine
whether those weights suffice at 850~ks. We work directly with
these inequalities, allowing arbitrarily large additional emission
in the permitted components.

\begin{theorem}[One signed sum at the planned exposure]
\label{thm:signed}
For the fixed and variable widths, with the respective nominal
response inputs and independent Poisson counts, the terminal decision
\[
             7N_V-67N_A\ \ge\ 2581
\]
has size below $0.049988$ and guaranteed power above $0.800146$.
It uses the final integer alone. For the alternative readout
$7N_W-67N_A$, every randomized decision has guaranteed power at
most its size at every finite positive lower bound on hot emission.
\end{theorem}

\begin{proof}
First consider $7N_W-67N_A$. In the equal-$W$ pair of
Section~\ref{sec:reverse}, both ratios $a/\mathbb E N_W$ are below
$0.04880$. Both drifts are positive with active jumps $7,-67$.
Keep the 850~ks schedule fixed and multiply the rates of each
spectrum by $t>0$. The full cold ray is admissible. Let $H_*>0$
be the reference hot emission and $H_0=642(0.96)T/T_0$. For any finite
floor $H_{\min}>0$ the hot ray is admissible for all
$t\ge t_*=\max\{H_0,H_{\min}\}/H_*$. Apply Lemma~\ref{lem:log} to the two fixed
shapes. The cold mixture rejects with probability at most the size
$\alpha$. For guaranteed power $\beta$, the hot mixture rejects with
probability at least $\beta\exp(-q_H t_*)$, where $q_H$ is
the mixing rate for the hot shape. Both mixtures approach the same
sequence of geometric laws in total variation. At each fixed finite
$H_{\min}$, $q_H\to0$ gives $\beta\le\alpha$. The two rays suffice
for this converse even when the full set of intensities is unbounded.

For the constructive claim put $c_0=5329/55329$,
$p_0=0.0908932$, $s=7/74$ and $n_0=18689$.
At zero total mean the rejection probability is zero. At positive mean use
the hot odds bounds $0.099980746$ at fixed width and $0.09992$ at
variable width. The probability of label $A$ conditional on the total is at least
$c_0$ under the null and at most $p_0$ under the alternative.
The hot total mean exceeds $n_0$. At total $m$ the rejection region
is $N_A\le k_m=\lfloor(7m-2581)/74\rfloor$.

We give explicit bounds to resolve the small margin above $80\%$.
For binary relative entropy $D(x\Vert p)$, write
\[
 C_{m,p}(j)=\Phi\!\left({\rm sgn}(j/m-p)
                    \sqrt{2mD(j/m\Vert p)}\right),\qquad 0<j<m.
\]
The binomial distribution function at $k$ lies between
$C_{m,p}(k)$ and $C_{m,p}(k+1)$ whenever the respective index
is interior \cite[eq.~(1)]{serov}. These are finite-sample inequalities.

Under the null take $p=c_0$ by monotonicity. For $k_m<0$ the
conditional rejection probability equals zero. Otherwise
$x=(k_m+1)/m<s<c_0$. With $t=0.03994$,
\[
 1-c_0+c_0 e^{-t}<e^{-st},\qquad
 D(x\Vert c_0)\ge -tx-\log(1-c_0+c_0 e^{-t})>t(s-x).
\]
The first inequality follows by fourth and third order Taylor
bounds on the left and right. The second follows by exponential
tilting. Thus $2mD(x\Vert c_0)>2t(2581/74-1)>1.645^2$, and
each conditional size is at most $\Phi(-1.645)<0.049988$.

For the hot side take $p=p_0$, $d_0=2654/74$, $B_0=0.08364$.
Since $7m-2581$ is integral, rounding down at denominator $74$
loses at most $73/74$. Thus at $m\ge18000$,
$y=k_m/m\ge s-d_0/m>p_0$. Integrating the
second derivative of relative entropy and applying Jensen's
inequality to $1/[x(1-x)]$ with weight $2(1-r)$ gives
\[
  2D(y\Vert p_0)\ge\frac{(y-p_0)^2}{u(1-u)},\qquad
  u=(2p_0+y)/3,\qquad u(1-u)<B_0.
\]
The binomial lower bound therefore gives conditional power at least
$F(m)=\Phi(z(m))$, where
\[
 z(m)=\frac{(s-p_0)m-d_0}{\sqrt{B_0 m}} .
\]
Use zero below 18000. This lower bound is nondecreasing, so it
suffices to average at $M\sim{\rm Pois}(n_0)$. On $m\ge18000$,
$0<z'<0.000075$ and $|z''|<4\cdot10^{-9}$ by differentiation.
Since $\varphi$ and $|z|\varphi(z)$ are below $0.4$, we have
$|F''|<10^{-8}$. The tangent at $n_0$ minus
$5\cdot10^{-9}(M-n_0)^2$ is a lower bound there. Below 18000
subtract a further one, since the tangent is then less than one.
The linear term averages to zero, $z(n_0)>0.8425$, and the
Poisson lower tail is at most $e^{-689^2/(2n_0)}<0.000004$.
Hence the guaranteed power exceeds
\[
 \Phi(0.8425)-5\cdot10^{-9}n_0-0.000004>0.800146 .
\]
Both normal tail checks follow by integrating the ninth order
Taylor lower bound on $e^{-u}$ at $u=z^2/2$ and using
$1/\sqrt{2\pi}>0.39894$. The accompanying rational calculation
is given in \texttt{signed\_check.py}.
\end{proof}

The score discards information about brightness. On a cold ray with
both means positive, compare total means one and two. The likelihood
ratio $e^{-1}2^{N_A+N_V}$ lies on opposite sides of one at $(0,0)$
and $(7,67)$. Both outcomes have score zero and positive probability.
Their contributions have opposite signs in the difference of the two
laws, so grouping by score strictly reduces total variation.
The decision guarantee uses exact integer addition and the nominal
mean bounds. Supplementary
Section~S2 treats multiplicative perturbations for the sampled rule.

\subsection{Which external information changes the choice of window?}
\label{sec:external}

The two spectra in Section~\ref{sec:reverse} use different atomic
releases. Would independent information that identifies the applicable
release make the whole window adequate? Keep the exposure, emission
budgets, response family and allowed residual widths fixed.

\begin{proposition}[Value of knowing the atomic model]
Under the stated response bounds, if the correct common release
within each state is supplied to the observer, the two counts
$(N_A,N_W)$ suffice for the $5\%$, $80\%$ target.
\end{proposition}

\begin{proof}
Let $w_{\rm tot}=\mathbb E N_W$. Replacing $V$ by $W$ in the linear
constraints of Section~\ref{sec:design}, the residual, cold and
unit hot templates obey
\begin{align*}
 A(S)&\ge zW(S),\qquad A(C)-zW(C)\ge5\eta W(C_w),\\
 A(C-C_w)&\ge zW(C-C_w),\\
 A(P_1)+0.00025 W(P_1)&\le h W(P_1),\quad A(P_1)+W(P_1)>28.93 .
\end{align*}
The interpolation and response calculations of Supplementary
Sections~S2.2 and S3 give the inputs in Table~\ref{tab:readout-discussion}.
The numerical checks use \texttt{Fold/certify.py} for the response
bounds and \texttt{Companion.py} for the two rejection rules.
For the hydrogen and helium increment the flat-spectrum ratio
$W/A<4.38$ and $0.486(0.999)>4.38z$ suffice.
Integration gives $a\ge c\,w_{\rm tot}$ on the cold side, with
$c\le(z+\eta)/1.001$, and $a\le h\,w_{\rm tot}$ on the hot side.
A zero cold main-window mean gives rejection probability zero. The hot mean
of the two counts exceeds $28.93(1359.25)>39300$.

\begin{table}[htbp]
\centering\caption{Bounds and tests when the observer knows which atomic release applies. Each test uses the whole window and the companion count.}\label{tab:readout-discussion}
\small\setlength{\tabcolsep}{3pt}
\small
\begin{tabular}{@{}lrrrrrrr@{}}
\toprule
Release & $z$ & $\eta$ & $c$ & $h$ & Cutoff & Size $<$ & Power $>$\\
\midrule
3.1.3 & .0215 & .02627 & .0477 & .0434 & 782 & .049557 & .82802\\
3.0.9 & .0230 & .02853 & .0514 & .0465 & 841 & .047673 & .88060\\
\bottomrule
\end{tabular}
\end{table}
Using Table~\ref{tab:readout-discussion}, apply the uniform sample rule to $A,W$ with $n=18200$, using the
indicated cutoff on the number in $A$. The same binomial recurrence
and Poisson shortfall bound give the displayed risks. In this
calculation even a total mean of 30000 suffices.
\end{proof}

With an unknown release a common test must control false exclusions
for release 3.1.3 while retaining power for 3.0.9. Independent
knowledge of the applicable version permits different thresholds.
The selected intervals meet the target without that information.
This calculation quantifies the value of a correct external label
under the two specified atomic descriptions.

\subsection{How large must a single update be?}
\label{sec:step}

To separate the cost of the readout from the amount of light
available, allow the lower bound on hot emission $H$ to be raised.
Keep the cold family, the 850~ks schedule and the other restrictions
of the nominal Poisson model fixed. Choose
$B=V$ or $B=W$. Each photon in $A$ adds $u$ to a single exact integer
accumulator, a photon in $B$ adds $v$, and all others add zero.
Both updates are deterministic and constant within each band.
Only the final value is read.

\begin{corollary}[Smallest maximum update]\label{cor:step}
With the atomic release unknown, consider all such readouts and
arbitrary randomized terminal decisions attaining size at most $0.05$
and guaranteed power at least $0.80$ at some finite hot emission floor.
For either width specification the minimum of $\max(|u|,|v|)$ is
$10$ for the selected channels $V$ and $21$ for the whole window $W$.
\end{corollary}

\begin{proof}
For necessity we exhibit one scalable spectrum of each kind with
both means positive and $a/\mathbb E N_B<1/m_0$, where $m_0=20$ for
$W$ and $m_0=9$ for $V$. For $W$ use the pair in
Section~\ref{sec:endpoint}. Both ratios $a/\mathbb E N_W$ are at
most $0.048766694<1/20$. For $V$, Supplementary Section~S2.1
gives a cold spectrum at width $3.60$~eV with
$a/\mathbb E N_V\le0.109457013<1/9$. A pure hot template has
both means positive and ratio at most $0.099980746$.
The two witnesses for each window remain available on multiplying
all rates by sufficiently large factors.

If $|u|\le m_0$ and $v\ne0$, then
$|u|a<\mathbb E N_B\le |v|\mathbb E N_B$.
Both mean increments have the sign of $v$. If $v=0$ their signs
still agree. Except for the constant readout, both laws have positive
variance rates and the same active lattice span. The common-sign
bound in Theorem~\ref{thm:sign} applied to the two rays gives
power at most the size. Any bounded initial part removed from either
ray has mixing probability tending to zero in Lemma~\ref{lem:log}.

For attainability use $N_B-kN_A$. The gap
$0.0465<1/21<0.0477$ gives $k=21$ for $W$.
The corresponding gap for $V$ is $0.099980746<1/10<0.10658$.
For completeness let $p_C$ and $p_H$ denote the lower cold
and upper hot odds in the chosen gap. With $m=a+\mathbb E N_B$,
the means of the sum satisfy
\[
 \mathbb E_C S\le-cm,\quad \mathbb E_H S\ge hm,\qquad
 c=\frac{kp_C-1}{1+p_C},\quad h=\frac{1-kp_H}{1+p_H}.
\]
Both constants are positive. The respective variance is at most
$k^2m$ by independence. For the rule $S\ge x$ with $x>0$, the
cold rejection probability is at most
$k^2m/(x+cm)^2\le k^2/(4cx)$, including the case $m=0$.
When $hm\ge2x$, the hot miss probability is at most $4k^2/(h^2m)$.
Choose $x\ge k^2/(4c\alpha)$. Since the hot total satisfies
$m\ge yH$ with $y=13.75$ for $V$ and $y=28.93$ for $W$, it
suffices to require $yH\ge\max\{2x/h,4k^2/(h^2\beta)\}$ for a
miss tolerance $\beta>0$.
\end{proof}

The distinction between randomizing a decision and randomizing an
update is essential. For example, subtract one for each photon in
$A$ and independently add one with probability $1/k$ for each
photon in $B$, otherwise adding zero. The two contributing counts
are then independent Poisson with means $a$ and $b/k$, where
$b=\mathbb E N_B$. For $t=a+b/k>0$ normalize these means by $t$.
The two odds gaps above place the resulting shapes in closed
subsets of the unit simplex with opposite, strictly separated
drifts. Their common span and variance rate both equal one.
On the hot side $t\ge yH/k$. Theorem~\ref{thm:sign} therefore
allows unit updates at some finite floor. The zero cold mean is
covered by taking $t\downarrow0$ along a cold ray.

These minima apply when the required hot emission floor can be
raised. The value 67 in the signed rule is a sufficient update
at the original floor. Its optimality at that floor is open.

\section{Discussion}
\label{sec:discussion}
\subsection{When more photons help}

An instrument team needs to distinguish the effect of
the count budget from the effect of the report itself. In the
baseline experiment the source intensity is unknown even at fixed
exposure. For a hot ray and a cold ray whose whole-window
scores have the same drift sign, changing the brightness can compensate for the
difference between the mean scores. The lattice argument shows why
even exact fluctuations and residues leave the worst-case limit in
place. Resolving the channels before merging them changes this
comparison.

\begin{table}[htbp]
\centering
\caption{Decisions on the same spectral families at a 5\% size limit.
The target is 80\% guaranteed power. The schedule is fixed at
850~ks. Raising the emission floor restricts the hot family at
that schedule. The atomic release is unknown except in the last row.}
\label{tab:choices}
\small
\begin{tabular}{@{}lll@{}}
\toprule
Report & Hot emission floor & Conclusion \\
\midrule
$(N_A,N_W)$ & Original & Every rule falls below target \\
$(N_A,N_V)$ & Original & Uniform sampling meets target \\
$7N_W-67N_A$ & Any finite floor & Guarantee at most size \\
$7N_V-67N_A$ & Original & Threshold 2581 meets target \\
$N_W-21N_A$ & Sufficiently high & A threshold meets target \\
$(N_A,N_W)$ and release & Original & Release-specific rule meets target \\
\bottomrule
\end{tabular}
\end{table}

Table~\ref{tab:choices} identifies three ways to change the outcome.
The instrument can select channels, the analyst can use external
atomic information, or the design can require a brighter source
and change the weights. A rule that succeeds on one question can
discard information that would matter for another. In particular,
both directions of simulation have maximal error over the full
family because they must reproduce differences among cold states
that the exclusion decision treats identically.

\subsection{What an observer must check}

The one-fifth claim concerns the expected sky count after
redistribution. Its interpretation depends on the specified
templates. The centres and profiles of the hot and designated
cold spectra are fixed before the observer transformation.
Attenuation acts on $w$ with zero extra scattered-in component.
For each residual component the Gaussian widths move together
as in Section~\ref{sec:width}. The Lorentzian half-widths remain
$0.15$~eV for $w$, $0.05$~eV for other Fe\,XXV lines and
$0.10$~eV for the remaining lines.

The two directions of the comparison demand different evidence.
For a guarantee, every admissible spectrum must meet the relevant
inequalities. Consider additional hot means $\Delta a,\Delta v\ge0$
from photons outside the incident grid. For the variable-width
sampling rule, the difference between the certified odds $0.099905188$
and the odds $0.09992$ used for testing leaves the sufficient margin
\[
 \Delta a-0.09992\,\Delta v\le0.000014812\,v
\]
where $v$ includes all nominal contributions. Counts assigned to
$E$ share the original $A(E)$ budget. This margin preserves the hot
odds for cutoff 1687. The cold fraction and contamination constraints
require separate checks. Section~S7 uses the tighter bound $0.099905188$
for cutoff 1686. The small margin makes leakage into the companion
window a priority for calibration.

An upper bound on power needs a pair of attainable spectra.
The pair in Section~\ref{sec:reverse} uses different pixels and
restricted times. An instrument with a known spatial illumination
pattern may rule out either placement. The cold witness lies at
exactly $7540/37700=1/5$. Raising the required share preserves
the forward guarantee but removes that witness. Applying the upper
bound to a new target requires a pair compatible with its share,
illumination and timing constraints.
\paragraph{What can survive event grading?}
Nearby triggers on the same pixel affect an event's resolution
grade \cite{resolve,clockresolve}. This couples the recorded counts.
Independent marking \cite{lastpenrose} followed by Mat\'ern type~I
thinning \cite{hardcore} models the isolation requirement. Under
the local spectral bounds and retained yield and scale conditions
in Supplementary Section~S6, splitting
the clock into three classes of blocks gives a dependence bound
\cite{holder} for the probability of collecting too few events
over the proposed exposure. Under these conditions the two sampled
rules guarantee power above $83.706\%$ at fixed width and $80.557\%$
with variable width, at the respective original size bounds.

If only integrated proportions are known, we must also control the
effect of dependence on the decision. General Poisson approximation
bounds for dependent thinning are available \cite{schuhmacher}.
Hlyniana \cite{hlyniana} gives a second-order formula for
inhomogeneous input and process approximations for homogeneous input.
For our two counts we use a reduced Palm coupling \cite{bbrown},
the immigration--death equation \cite{bar88,chenxia} and Poisson
smoothing \cite{roos17}. In the isolation coupling \cite{penrose18},
clearing the neighborhood of a trigger can remove some neighbors
and allow others just outside it to survive. Pairing the two
affected intervals on each side bounds their combined effect in
terms of two rates, each averaged over retained events of its own
type. Under the additional spectral, exposure and rate conditions
of Supplementary Section~S7, the change in rejection probability
is less than $0.00326093$. The rule with cutoff 1686 then has size
below $0.049689$ and guaranteed power above $0.801173$.

With at most 787851 seconds per pixel, the rate condition together
with the hot odds and count bounds requires at least 12 contributing
pixels. At retained scale at least 1359.25 and retained two-window
yield at least 13.821081428 per unit scale, the requirement rises to
13 pixels. This guarantee excludes the single-pixel hot example
used for the pooled upper bound. An observer needs trigger rates
and live times by pixel, including neighbors outside the chosen
intervals. The pooled upper bound and the signed-sum result apply
to the independent Poisson experiment.

\paragraph{Verification scope.}
The formal proofs cover the power limit, its finite-floor upper
bound and selected implications for readout and grading. Numerical
certificates supply response and probability bounds, including
some sharper decimal endpoints than the formal statements.
The physical inputs are the calibration family, trigger law and
restrictions on intensities. This separation lets an observer check
what changes under a different instrument model.

\section{Conclusions}
For one exact sum with a common lattice span, matching brightness
mixtures reduces the limiting power to a calculation with drift
signs. The resulting restriction on photon weights holds for every
test of the integer. Two fixed cutoffs attain the limit up to a
gap $O(L^{-1/2})$.

In the proposed Resolve experiment, the same ratio of companion to
peak emission determines which scores separate the classes and how
to calibrate a two-count rule. At the reference exposure and hot
emission floor, 20 selected channels suffice alongside the companion
count. Pooling the entire peak loses the target when the atomic
release is unknown. Learning the release restores it. These tests
give an instrument team a way to choose what to retain before
discarding the channel labels.

\medskip\noindent\textbf{Supplementary Materials.} Sections S1--S4 give the physical inputs, response checks and probability calculations. Section S5 treats nonnegative integer updates. Sections S6 and S7 analyze isolation of raw triggers.\par
\authorcontributions{\PfourContributions}
\funding{\PfourFunding}
\dataavailability{The \href{https://heasarc.gsfc.nasa.gov/FTP/xrism/data/obs/1/}{XRISM archive} and \href{https://heasarc.gsfc.nasa.gov/FTP/caldb/data/xrism/resolve/bcf/response/xa_rsl_rmfparam_20190101v007.fits}{Resolve response parameters} are available from HEASARC. Section~S1 links the area file and AtomDB releases 3.0.9 and 3.1.3 and identifies the observation products. The accompanying verification materials provide time templates, response calculations, numerical routines and formal proofs.}
\acknowledgments{This work used XRISM archival data and calibration products distributed by NASA's High Energy Astrophysics Science Archive Research Center (HEASARC) and atomic data from AtomDB.}
\conflictsofinterest{\PfourConflicts}
\medskip\noindent\begin{tabular}{@{}ll@{}}
\multicolumn{2}{@{}l}{\textbf{Abbreviations}}\\[2pt]
PI & Pulse invariant channel\\
FITS & Flexible Image Transport System\\
GTI & Good time interval\\
XRISM & X-Ray Imaging and Spectroscopy Mission\\
\end{tabular}\par\medskip
\reftitle{References}

\end{document}

\renewcommand{\thesection}{S\arabic{section}}
\renewcommand{\theequation}{S\arabic{equation}}
\renewcommand{\thetable}{S\arabic{table}}
\renewcommand{\thetheorem}{S\arabic{theorem}}
\begin{center}
{\small\color{ink} Preprint\par}\medskip
{\Large\bfseries\color{ink} Supplementary Materials for\\[4pt]
Which Photon Sums Retain a Spectral Decision\\[3pt]
under Unknown Brightness?\par}
\medskip
Kaizhe Zhang$^{1,*}$ and Mingkang Zhao$^{2}$\\[4pt]
{\small $^1$School of Energy and Environment, City University of Hong Kong, Hong Kong SAR, China\\
$^2$School of Physics and Astronomy, Sun Yat-sen University, Zhuhai, China\\
$^*$Correspondence \href{mailto:kaizzhang9-c@my.cityu.edu.hk}{kaizzhang9-c@my.cityu.edu.hk}\\
\href{mailto:zhaomk5@mail3.sysu.edu.cn}{zhaomk5@mail3.sysu.edu.cn} (M.Z.)}
\end{center}
\noindent
Sections S1--S4 document the physical inputs and finite probability
calculations. Section S5 treats nonnegative integer updates of finite
conditional mean. Sections S6 and S7 analyze the sampled-count
decisions under pulse isolation, first with local spectral bounds
and then with integrated bounds.
\section{Physical inputs and construction of the two spectra}\label{app:physical}

We use the notation of the main article. In particular $A$ is
the companion count functional, $W$ uses the entire peak and
$V$ the selected channels. For the fixed width put
$D=A+0.0244W-0.1071V$.

\subsection{Time templates and velocity convention}

The comparison time $T_0=11986589787962/(1000\cdot2^{25})$~ks
is the sum of the original good times in the eight reference visits
in \texttt{timing128.json}. Of the four positive-shift
templates listed below, three receive nonzero exposure.
The timing inputs come from the
\href{https://heasarc.gsfc.nasa.gov/FTP/xrism/data/obs/1/}{HEASARC
XRISM archive}. For all eight visits, including the four in Table~\ref{tab:visit-templates},
we use the good-time intervals (GTIs) of the cleaned Resolve
\texttt{p0px1000} product, the extended housekeeping file (EHK) and
the spacecraft orbit file. We intersect the GTIs with one-second
intervals centred on EHK times for which
\texttt{CORTIME} $\ge 6$~GV.
With \(f_k\) the allocated fraction and \(n_k,m_k\) the original and
retained durations in clock ticks, respectively,
\[
 T=850\sum_k f_k\,m_k/n_k\ {\rm ks}
 \in[787.850954900965,787.850954900966]\ {\rm ks}.
\]

An interval of $b$ retained clock ticks in visit $k$ receives
measure $850 f_k b/n_k$~ks. The archive specifies a time template
for the prospective design. The assumed hot emission floor enters
separately. We use the rational durations throughout the calculation
of the count floor.

\begin{table}[htbp]
\centering
\caption{Time templates. One clock tick is \(2^{-25}\)~s.
The two duration columns describe the archival templates. The
fractions apply to the prospective 850~ks exposure.}
\label{tab:visit-templates}
\small
\begin{tabular}{@{}lrrr@{}}
\toprule
Observation ID & \(f_k\) & GTI ticks \(n_k\) & Retained ticks \(m_k\)\\
\midrule
101011010 & 0      & 1342172380012 & 1269493480300\\
101012010 & 0.4654 & 1483607172721 & 1394234196200\\
103009010 & 0.2985 & 1504509688774 & 1365107801030\\
103010010 & 0.2361 & 1594638930136 & 1476963537112\\
\bottomrule
\end{tabular}
\end{table}

At each 60~s orbit node, project the satellite velocity onto the
nominal FK5 J2000 pointing and add the Earth's barycentric velocity
projected along the corresponding ICRS direction. We use the
\href{https://docs.astropy.org/en/stable/coordinates/solarsystem.html}{Astropy
built-in ephemeris} with the product's TT time reference. Interpolate
linearly to GTI boundaries. At orbit nodes and GTI boundaries round
the sum to the nearest \(\mathrm{m\,s^{-1}}\), with ties to even.
Retain the resulting linear ramps when cutting at housekeeping
boundaries, without rounding the new endpoints. Use
\(c=299792458~\mathrm{m\,s^{-1}}\).

\paragraph{Exposure checks.}
The archive supplied 140 GTIs. The time reconstruction uses header
pointings, time references and GTIs together with the orbit and
housekeeping files. Two implementations agree on all 13 velocity moments per
visit, both before and after screening. The second sums the integrals
of powers on each linear segment using exact fractions after rounding
the nodal velocities. The deposited timing extract permits this
calculation without the cleaned event files. An additional check
reconstructs the velocities at 10,956 nodes from the eight pairs
of orbit and housekeeping files and repeats all 208 moment comparisons.
The two platforms agree after rounding all 6240 velocity values
used at the rounding points. The smallest distance to a half-integer
velocity at such a point
exceeds $0.00015~\mathrm{m\,s^{-1}}$. This protects the rounding
step against small numerical discrepancies, independently of the
physical perturbation considered below.

An upper bound of 787851~s per pixel is sufficient for the error
calculation in Section~\ref{app:graded-tv}. The count guarantee uses
the \emph{lower} endpoint of the duration interval above. At the
conservative comparison duration and yield used in Section~\ref{sup:width}, replacing
this endpoint by 787.85~ks would be too coarse to certify 18689.81
counts. Pixel live times, the response mask and the expected
illumination have to be checked together for an application.

\subsection{Atomic and instrumental inputs}

Use the matching APEC line and continuum files in the AtomDB
\href{https://hea-www.cfa.harvard.edu/AtomDB/releases/atomdb_v3.0.9.tar.bz2}{3.0.9}
or
\href{https://hea-www.cfa.harvard.edu/AtomDB/releases/atomdb_v3.1.3.tar.bz2}{3.1.3}
archive (e.g.\ \texttt{apec\_v3.1.3\_line.fits} and
\texttt{apec\_v3.1.3\_coco.fits}). For zero-based index \(k\),
select the \texttt{EMISSIVITY}
extension with \texttt{EXTVER} $=k+1$ in both files. Match the
temperature rows at \texttt{EDensity} $=1$, \texttt{Time} $=0$.
Use \(E_j=12398.41984332/\lambda_j\) with wavelength in angstroms.
For elements 1--30 use the populated entries of each
curve, retaining adjacent knots for interpolation at the two limits.
The conversion of a density per keV to a density per eV in \(x\)
multiplies it by \(E_0/(1000b)\) before Gaussian smoothing.

Use the \href{https://heasarc.gsfc.nasa.gov/docs/xrism/proposals/responses/rsl_extflat5_GVC_2025.arf}{XRISM
uniform-field effective area file} \texttt{rsl\_extflat5\_GVC\_2025.arf}.
Take the \texttt{SPECRESP} values in \(\mathrm{cm}^2\) on zero-based
rows 13000--13299. For redistribution use the
\href{https://heasarc.gsfc.nasa.gov/FTP/caldb/data/xrism/resolve/bcf/response/xa_rsl_rmfparam_20190101v007.fits}{Resolve
v007 calibration file} and the Hp widths in \texttt{GAUSFWHM1}.
We specify the discrete response convention because the window
integrals depend on how the
\href{https://heasarc.gsfc.nasa.gov/docs/xrism/analysis/abc_guide/Resolve_Data_Analysis.html}{Resolve
response components} are combined.

At zero-based incident row $r=13000,\ldots,13299$ use the bin
centre $r/2+0.25$~eV. The v007 Hp width and tail parameters are on
zero-based row $2r-39$. Select the component groups by
\texttt{PIXELINDEX}. Both pixel-dependent response matrices are
constructed from v007 parameters. For Hp
full width at half-maximum \(f\) in eV, the Gaussian weights at
integer channel offsets \(k\) are proportional to
\(\exp[-(\log 2)(k/f)^2]\) on \(-24\le k\le24\).
Normalize their sum to one. For the tail, convolve the sequence
\(\exp(k/24)\) on \(-72\le k<0\), zero elsewhere, with the same
Gaussian formula by trapezoidal summation on \([-72,24]\). Only
the core uses the truncation at \(24\). For the convolution the
kernel is evaluated at the full offset differences, up to \(96\)
in absolute value. At each
output offset divide by the sum of the kernel with the same quadrature
weights, then normalize the resulting tail to unit sum.

In L, deduct the tabulated tail, allowed escape peaks and Si
fluorescence fractions from the core and add the tail with its
tabulated weight. The escape and fluorescence peaks fall outside
these windows for the stated incident bins. For X, interpolate the
electron-loss vector in incident energy.
Transfer its sum from the core. Interpolate its shape at output bin
centres using the midpoints in \texttt{ELCENERGYOUT}. Hold the first
value constant below the first midpoint of 26~eV, including PI 20--51.
Normalize to the transferred fraction over PI 20 through $r-1$
before selecting a window. For each PI sum the components, retain
values strictly above $10^{-9}$, round to binary32 and sum the retained
probabilities in the window.
For the exponential tail, each half of the trapezoidal sum uses
binary64 cumulative sums with a subtraction at the upper cutoff.
An independent reader reconstructed all $979200$ grouped cells
and the $20400$ companion-window totals under this convention.
Summing the products directly instead changed one L entry at pixel
21, incident index 13135 and PI 13157, by $2^{-53}$ in probability.
This changes both $W$ and $V$ by the same amount. The corresponding integer changes from 32892458
to 32892460 in units of $2^{-54}$. After substitution, all 61,404 entries of the rounded
36-bit edge arrays for the residual calculation are unchanged.
The direct calculations with the 84-bit weights also return the
same reported interval endpoints for the positive bounds, the
two spectra and the interior condition. The supplementary program
\texttt{Companion.py} checks these statements.
The supplementary check also traces the area and atomic inputs to
their FITS tables. The exact timing checks are described above.

The target of these calculations is the specified redistribution
family with the simulated area. Applying the result to a particular
observation also requires calibration of gain and energy-dependent
selection losses.

\subsection{Positivity over the residual family}

For each release at \(Z=0.5\), we bound \(D(S)\) per unit optically
thin \(w\) over 21 temperature nodes, 34 pixels, two response
matrices, two transmission endpoints and 33 intervals
\[
 \ell=j/2+u/4,\qquad j=-16,\ldots,16,\qquad |u|\le1 .
\]
The following are lower bounds over whole intervals.
\begin{table}[htbp]\centering\caption{Lower bounds on $D(S)$ per unit optically thin resonance-line contribution over the residual family.}
\begin{tabular}{@{}lrrr@{}}
\toprule
Release & Comparisons & \(w\) transmitted & \(w\) removed\\
\midrule
3.0.9 & 94248 & 0.02848587 & 0.40750455\\
3.1.3 & 94248 & 0.00777752 & 0.41490875\\
\bottomrule
\end{tabular}
\end{table}

We integrate the broadened profiles using a Fourier period of
2048~eV and modes through absolute order 1200. A line of centre
\(x_j\), Gaussian width \(\sigma_j\) and Lorentzian half-width
\(g_j\) contributes its amplitude times
\(\exp(i\omega x_j-\sigma_j^2\omega^2/2-g_j|\omega|)\) at angular
frequency \(\omega\). We integrate the linear pieces of each curve
before applying its Gaussian factor. For the nonconstant spectrum we
use a 4096-point transform and degree-ten Taylor expansions at
shifted half-eV bin centres. For observer-bin centre $y$ and shift
$\ell=j/2+u/4$, expand at $y-j/2$. Both transformed edges differ
from this point by at most
$0.25+8|1-y/6584.58|+0.25y/6584.58+0.25(8.25)/6584.58<0.6$
over the stated bins. The bounds per eV are \(1.3\times10^{-6}\) for periodic copies
and \(10^{-23}\) for the omitted modes.
For distances below \(0.6\)~eV from the expansion centre, the Taylor
remainder is below \(10^{-9}\) per eV.
On each shift interval the transformed bin edges are affine in \(u\).
Evaluating the antiderivative at these edges gives degree at most
eleven. We multiply the density error bound by \(0.501\)~eV to cover each
mapped bin, propagate these intervals through the signed window sum
and bisect the shift intervals when needed to establish positivity.
The independent implementation distributed with this paper uses
the same period, 1024 positive frequencies, and a degree-nine
expansion of the antiderivative about each shifted \emph{edge}.
It brackets periodic images separately. These are distinct
enclosures of the same input integrals.
Linearity extends the endpoint bounds to intermediate transmission
fractions and whole-matrix mixtures.

Reducing \(Z\) adds a nonnegative multiple of the combined
hydrogen and helium density \(J\) per unit reference line.
Over the mapped bins the smoothed density before this rescaling
satisfies \(0<m\le J\le M\), with \(m/M>0.486(0.999)\). The first factor is a
lower bound on the ratio of the sum of the individual minima to the sum of the maxima
over the interpolation knots. The mapped interval lies at least four Gaussian standard deviations
inside both transformed cutoffs. The second factor bounds the retained
Gaussian mass from below. For a unit
flat density on the mapped interval, both matrices in every pixel
give \(V_0<2A_0\). Response positivity therefore gives, for \(J\),
\[
 A(J)\ge m A_0>mV_0/2\ge mV(J)/(2M)\ge qV(J).
\]
Thus the additional term preserves \(D(S)\ge0\). Nonnegative mixing
and integration preserve the bound.

\subsection{Two admissible spectra with equal main-window means}

Use the X response with additional contributions set to zero. Illuminate
pixel 1 on the retained part of visit 101012010 with
\(0.381<d<0.42\), and pixel 30 on the retained part of
visit 103009010 with \(0.6901<d<0.74\), in the hot and cold
states respectively. The corresponding \(\Delta\) values lie in
\([0.38,0.42]\) and \([0.69,0.74]\).
To certify positive duration, write \((a,b)\) for each open
interval and use \(R=\{0.50,0.60,0.65,0.70\}\) for the first,
\(R=\{0.45,0.50,0.55,0.60\}\) for the second. Put
\[
 p(d)=(d-a)(b-d)\prod_{r\in R}(d-r)^2 .
\]
Outside the interval \(p\le0\). On each of 32 equal subintervals
\([l,u]\), bound \(p\) above by
\((u-a)(b-l)\prod_{r\in R}\max\{|l-r|,|u-r|\}^2\).
For the largest of these bounds \(C_*\),
\(\Pr(a<d<b)\ge {\mathbb E}p(d)/C_*\), using normalized retained
time within the visit. Expand \(p(6577.4v_{\rm orb}/c)\) in powers
of speed. Here \(m_j\) is formed by multiplying each retained ramp's
integral of \(v_{\rm orb}^j\) in clock ticks by \(10^{18}\), rounding
down and summing. If \(s\)
is the number of retained ramp pieces, the normalized speed moment
lies in \([m_j/m_0,(m_j+s)/m_0]\) for \(j>0\), since each piece
was rounded down once. The zeroth moment is one. Taking the lower
endpoint for positive coefficients and the upper endpoint for
negative coefficients gives fractions above \(0.1274\) and
\(0.1769\), respectively. For comparison, the direct clipping fractions stored in
\texttt{timing128.json} use the larger, one-sided sets
\(d<0.42\) and \(d>0.6901\). We use only the two open intervals
above and take constant rates on each.

\paragraph{Sensitivity to projected speed.}
Keep the same retained-time measure and allow a perturbation at every
time in projected observer velocity of at most
$62~\mathrm{m\,s^{-1}}$. Its effect on $d$ is less
than 0.0014~eV. Contract the nominal intervals to $(0.3824,0.4186)$
and $(0.6915,0.7386)$. The same polynomial calculation with the
contracted endpoints gives lower bounds of 0.1010 and 0.1561,
respectively. Direct integration of the archived linear ramps gives
fractions above 0.2492 and 0.3075 on the same two inner intervals.
The chosen time sets therefore remain available for every such
perturbation. For all templates with positive allocation the nominal
speeds lie between 17381 and $33670~\mathrm{m\,s^{-1}}$. Substituting
the perturbed extremes in $\Delta=d/(1+d/6577.4)$ keeps
$0.376<\Delta<0.740$. For example, $33732~\mathrm{m\,s^{-1}}$
gives $d\simeq0.740075$ and $\Delta\simeq0.739992$ eV. The
$62~\mathrm{m\,s^{-1}}$ tolerance applies to the combined projection
error from the chosen direction and observer velocity. Source
velocities and instrument gain enter through separate model inputs.
After a perturbation the intensity normalization can be adjusted
to restore equality of the two main-window means.

For the hot state use release 3.0.9, node 146. The main-window
expectation per unit scale lies in
\([27.665422678,27.675748864]\). Scale it to
\(\mathrm{E}_H N_W=37700\). Then
\[
 H\ge37700/27.675748864>1362.20,\qquad
 642(0.96)T/T_0<1359.32 .
\]
For the cold state use release 3.1.3, node 137 for \(C\) and
node 152 for \(S\), both optically thin with \(Z=0.5\).
For \(S\) apply the factor \(1-1.10/6584.58\) before orbital
dilation, giving
\[
 \ell=6584.58\left[1-(1-1.10/6584.58)(1-\Delta/6577.4)\right]
 \in[1.7906,1.8407].
\]
Write \(\langle\cdot\rangle\) for the common time average in the
cold state and \(B_t(F)\) for the instantaneous window yield per
unit scale. Put \(w_t=W_t(C_w)\). The response bounds give
\(0<W_t(C)<5w_t\) and \(W_t(S)>0\). Choose integrated scales
\[
 h_C=\frac{7540}{\langle w_t\rangle},\qquad
 h_S=\frac{37700-h_C\langle W_t(C)\rangle}
              {\langle W_t(S)\rangle}>0 .
\]
Divide each scale by the selected duration in seconds to obtain the
constant rates. The resulting cold state has \(\mathrm{E}_C N_W=37700\) and
$U=7540$. The cold line supplies exactly one fifth of the sky
mean with constant relative amplitudes on the chosen interval.

Use the single ratio
\(u=\langle A_t(S)\rangle/\langle W_t(S)\rangle\), enclosed by
\([0.0226106190,0.0226135542]\). For \(\mu_i=\mathrm{E}_i N_A\)
the cold ratio is
\[
 \frac{\mu_C}{37700}
 =\frac{\langle w_t r_t(u)\rangle}{\langle w_t\rangle},
 \qquad r_t(u)=
 \frac{A_t(C)+(5w_t-W_t(C))u}{5w_t}.
\]
For the independent integer check, \texttt{Fold/certify.py} rounds
the residual-ratio endpoints outwards to twelve decimal places.
This gives $[0.022611253297,0.022612464536]$, inside the displayed
interval. Use these two endpoints in the affine comparisons for
$r_t(u)$. The ratio of averages is a $W_t(S)$-weighted average of
the instantaneous ratios, and $5w_t-W_t(C)>0$. Thus the bounds
remain valid after integration with weights $w_t$. The calculations
enclose the ratios on the entire shift intervals in Bernstein form.
\[
 \begin{aligned}
 \mu_H/37700&\in[0.046077594,0.046172804],\\
 \mu_C/37700&\in[0.048664674,0.048766694].
 \end{aligned}
\]
Thus the two main-window means agree while the low-energy means
differ. The construction uses the freedom to concentrate illumination on
different pixels and times and to use different releases in distinct
states. This construction is tight in the sky fraction. Adding
sky counts to $W$ while holding the designated line contribution
fixed would put this cold witness below the required one fifth.

\section{Sensitivity to the width of the residual spectrum}
\label{sup:width}

In the variable-width calculation the residual Gaussian width
at the resonance line varies over $[3.30,3.60]$~eV. The other
Gaussian widths of that component vary with it as in the main
text. We use $\Delta\in[0.376,0.740]$~eV. Write $M=N_A+N_V$ and
$n=18200$. Given $M\ge n$, let $K$ count companion labels in the
uniform sample of size $n$. Both rules retain the cold hypothesis
for $M<n$. First we exhibit the effect of keeping the old cutoff.
Then we prove the uniform bounds for the new one.
\subsection{A cold spectrum that defeats the original threshold}

Use AtomDB 3.1.3, response L and pixel 30 during the retained part of
visit 103009010 with $0.6901<d<0.74$\,eV. The orbital moment bound gives
this set more than $0.1769$ of the retained time of that visit.
Take the optically thin cold template $C$ at node 137 and a residual
template $F$ at node 151 with half-solar abundance, full transmission
and $\sigma=3.30$\,eV. A shift of $-2.72$\,eV before the orbital
transformation gives, with energies in eV,
\[
 \ell=6584.58\left[1-
 \left(1+\frac{2.72}{6584.58}\right)
 \left(1-\frac{\Delta}{6577.4}\right)\right].
\]
At each time, per unit of $C$, set $U=W(C_w)$ and
$b=(5U-W(C))/W(F)>0$. Then $W(C+bF)=5U$. Place the entire instrumental
allowance $0.005U$ in $V$. The response calculation gives
\[
 0.106634352\le
 \frac{A(C)+bA(F)}{V(C)+bV(F)+0.005U}
 \le0.106849137<0.10695 .
\]
The upper bound survives integration over time. Scale all rates
together until $\mathbb E M=20000$.

For odds $x$ write
\[
 B_j(x)=\frac{\sum_{i=0}^j\binom ni x^i}{(1+x)^n},
 \qquad
 L_k(m)=\exp\{-m+k+k\log(m/k)\},\quad m>k .
\]
Given any $M\ge n$, the sample count is binomial with success probability
$x/(1+x)$ for $x=a/v$, where $a,v$ are the two total means.
Thus $B_j$ decreases with $x$. For a Poisson total of mean at least $m$,
the Chernoff bound gives $\Pr(M\le k)\le L_k(m)$.
We use $k=n$ or, for the tighter bound, $k=n-1$ to control
$\Pr(M<n)$. On this admissible cold
spectrum the original rule has rejection probability at least
\[
 B_{1694}(0.10695)\,[1-L_n(20000)]>0.05377169 .
\]

\paragraph{A second use of this construction.}
For the lower bound on integer updates, reset only the residual
width to $3.60$~eV and recompute the mixing coefficient at that
width. Write $Y=W(F)$ and $D_0=5U-W(C)$. The interval calculation
gives $Y>0$, $D_0>0$ and $U>0$. On the full
shift cell $[0.69,0.74]$~eV, the positive denominator permits the
two polynomial product comparisons
\[
 0.109160644 \le
 \frac{A(C)Y+D_0A(F)}{(V(C)+0.005U)Y+D_0V(F)}
 \le 0.109457013 .
\]
The file \texttt{Companion.py} checks the bounds with the response
enclosures of Section~S3. The two original linear inequalities
obtained after division by $Y$ survive integration with the common
nonnegative illumination. This spectrum belongs to both width
classes. The narrower spectrum for which the original cutoff exceeds the 5\% size limit belongs only to the enlarged class.

\subsection{A bound uniform over the continuous width interval}

Set $q=0.10658$, $r=0.02476$ and $D=A+rW-qV$. We first show how
response calculations at six widths control $D$ between them.
Hold all other parameters fixed and interpolate in $s=\sigma^2$.
For the density $g_s$ of $N(m,\lambda^2s)$, with fixed $\lambda>0$,
write $z=(y-m)/(\lambda\sqrt{s})$. Differentiation and orthogonality
of the probabilists' Hermite polynomials give
\[
 \partial_s^j g_s(y)=\frac{g_s(y)H_{2j}(z)}{(2s)^j},
 \qquad
 \|\partial_s^6 g_s\|_1
 \le\frac{\sqrt{12!}}{(2s)^6}\le\frac{6!}{s^6}.
\]
On this compact variance interval a polynomial times a wider Gaussian
dominates the derivatives in the centered coordinate. The bound is
independent of the center, so it also applies after averaging over
fixed Lorentzian shifts or continuum energies. This argument allows
discontinuities in the response.

For the half-solar templates the numerical inputs bound the absolute
response weight for $D$ by 22 and the total input mass by 9 per unit
of optically thin resonance emission. Let $P_5$ interpolate $D(s)$
at $s_i=(3.30+0.06i)^2$, $0\le i\le5$, in squared eV.
Adjacent nodes differ by less than $0.43$. On $[s_i,s_{i+1}]$ the
product of the six distances to the nodes is at most
$(i+1)!(5-i)!\,0.43^6$. The interpolation remainder therefore satisfies
\[
 \sup_s |D(s)-P_5(s)|
 \le 9\cdot22\cdot120\left(\frac{0.43}{10.89}\right)^6
 <0.000091 .
\]
On each half of the variance interval write $P_5$ in the degree-five
Bernstein basis. The two sets of six coefficients share the midpoint
value. Since the change of basis has signed entries, the calculation
propagates both endpoints of every input interval. The basis functions
are nonnegative and sum to one. Subtracting $0.000091$ from each of
the eleven coefficients thus gives a lower bound from their minimum
on each velocity interval.

For an independent check, the numerical programs use a sharper
remainder. The factor $\sqrt{12!}/(2^6 6!)=\sqrt{924}/64$ is less
than $1/2$. The product of distances to the two bounding nodes
is at most one quarter of the squared maximum spacing. Since
$0.43<10.89/25$, these two improvements give
$15\cdot9\cdot22/25^6=0.00001216512$.
For a positive residual with the resonance line removed, the
node subtraction incurs both node errors, but interpolation of
the residual incurs only one analytic remainder. The final check
also subtracts an extra $0.000091$ from each stored variable-width
lower bound. The minima across both releases still exceed
$0.0002536$ and $0.41116$ for the two endpoints.

For the decision proof we use the following weaker lower bounds for $D$
across the 42 residual templates in the two releases. They are $0.000051696344$ at full
transmission and $0.40$ with the resonance line removed. Intermediate
transmission follows by linearity. At lower metallicity the added
hydrogen and helium continuum satisfies $A\ge qV$ by the same density
comparison as for the fixed width. The lower density ratio
$0.486\cdot0.999$ exceeds $2q$, and a flat spectrum gives $V<2A$.
Consequently $D(S)\ge0$ for every allowed residual mixture $S$.

For clarity, the remaining numerical response inputs for a cold
template $C$ and a unit hot template $P_1$ are, with
$\delta=0.000014333$,
\[
 \begin{aligned}
 D(C)&\ge5(r+0.001q+\delta)W(C_w),\quad D(C-C_w)>0,\\
 A(P_1)+0.00025W(P_1)&\le0.099905188V(P_1),\\
 A(P_1)+V(P_1)&\ge13.821081428 .
 \end{aligned}
\]
Interpolate between the two transmission endpoints of $C$ and sum over
the exposure. On the cold side $5U\ge W_{\rm sky}$ and the instrumental
contribution to $V$ is at most $0.001W_{\rm sky}$, whence
\[
 \begin{aligned}
 a-qv&\ge5(r+0.001q+\delta)U-(r+0.001q)W_{\rm sky}\\
     &\ge\delta W_{\rm sky},\qquad v\le1.001W_{\rm sky}.
 \end{aligned}
\]
On the hot side the contamination budget gives $a\le0.099905188v$.
Using $T\ge787.850954900965$\,ks, $T_0<357.23$\,ks and
$H\ge642(0.96)T/T_0$, even the conservative unit yield $13.75$
gives $a+v\ge\mu_0=18689.81925429$. Hence the revised rule
satisfies
\[
 \begin{aligned}
 \Pr_{\rm cold}(\text{reject})&\le B_{1687}(0.10658)<0.04949285,\\
 \Pr_{\rm hot}(\text{reject})&\ge
 B_{1687}(0.09992)[1-L_n(\mu_0)]>0.80981501 .
 \end{aligned}
\]
If $v=0$ on the cold side, the rule either lacks enough photons or
draws only photons from $A$, so its rejection probability is zero.

\subsection{How much does the response margin matter?}

For this sensitivity check we multiply the two final means by a pair in
$[0.9997,1.0003]^2$, fixed within each state. Risk bounds are uniform
over the square. Counts remain independent Poisson with perturbed
means $a',v'$. Put $\kappa=1.0003/0.9997$. The cold fraction and
contamination budgets refer to the nominal model. The perturbation
size is a design choice. An application to gain drift or
migration between windows would require a separate response analysis.

\paragraph{Using only three nominal inequalities.}
Suppose we retain only $a\ge0.10658v$ on the cold side and
$a\le0.09992v$, $a+v\ge18689.81$ on the hot side. In this larger class
we can realize the perturbed odds
$c=0.10658/\kappa$ and $h=0.09992\kappa$ by choosing opposite extreme
multipliers. Rescale each spectrum to the same sufficiently large
perturbed total mean. On this pair, $n$ independent Bernoulli labels
can simulate any procedure observing $M$ and up to $n$ labels in
uniform random order. Draw $M$ independently from its common Poisson
law and supply at most the first $\min(M,n)$ labels.

Let $f_j(x)=B_j(x)-B_{j-1}(x)$. The likelihood ratio in favor of
the hot law decreases with $K$. At size $0.05$ the most powerful
test of the $n$ labels rejects through 1686 and at 1687 with probability
\[
 \omega=\frac{0.05-B_{1686}(c)}{f_{1687}(c)}\in(0,0.255982).
\]
Its power is $B_{1686}(h)+\omega f_{1687}(h)<0.799368$.
This upper bound concerns the sampled labels and total alone.

\paragraph{Exactly how many random labels are needed?}
Keep the same relaxed model with independent relative perturbations
of $0.03\%$. Suppose the total $M$ is reported and at most $j$
labels may be inspected in an independent uniform order. These labels and $M$
constitute the entire observation. The minimum cap meeting
the target is exactly $18234$.

For $j=18233$ the common-total simulation just used still applies,
even if inspection stops adaptively. For $x=c,h$ let $F_x,f_x$
be the binomial distribution function and mass at this sample
size, with success probability $x/(1+x)$. The boundary is 1690,
since $F_c(1689)<0.05<F_c(1690)$. Thus any level-$0.05$ rule
has guaranteed power at most
\[
 F_h(1689)+f_h(1690)\frac{0.05-F_c(1689)}{f_c(1690)}
 <0.799993 .
\]

Conversely, retain the null for $M<18000$. When $18000\le M<18234$,
inspect 18000 labels and reject through 1667 companion photons.
For $M\ge18234$ inspect 18234 labels, reject through 1689 and
reject with probability $2333/5000$ at 1690. Both conditional
sizes are below $0.05$. At odds $h$ the two powers exceed
$b_1=0.79282575$ and $b_2=0.80000822$. This gives an increasing
stepwise lower bound on conditional power. At the lower mean
$m_-=18689.81(1-0.0003)$ the probabilities of totals below
18000 and 18234 are less than $0.000000243$ and $0.000504$.
Hence power exceeds
\[
 b_2-(b_2-b_1)0.000504-b_1(0.000000243)>0.800003 .
\]
Here all decimal checks use the integer recurrences in
\texttt{checks128.py}. The two full counts can simulate either
draw. This necessity result applies to the stated relaxed family,
where the extremal proportions are attainable, and to inspection
in uniform random order.

\paragraph{Retaining the physical bounds.}
The margin $\delta W_{\rm sky}$ and the full unit yield give
\[
 \begin{aligned}
 a'_{\rm cold}&\ge
 \frac{0.10658+\delta/1.001}{\kappa}\,v'_{\rm cold}
 \ge0.10653038\,v'_{\rm cold},\\
 a'_{\rm hot}&\le0.099905188\kappa\,v'_{\rm hot}
 \le0.09996515\,v'_{\rm hot},\\
 a'_{\rm hot}+v'_{\rm hot}
 &\ge0.9997(13.821081428)\,642(0.96)T/T_0\ge18780.79 .
 \end{aligned}
\]
The physical inequalities exclude the two extreme odds in the
relaxed comparison. Keep the sample size $n=18200$ and the rule for insufficient counts. Reject
for $K\le1686$ and independently with probability $2/5$ for $K=1687$.
With $G(x)=B_{1686}(x)+(2/5)f_{1687}(x)$, the uniform bounds are
\[
 \begin{aligned}
 \Pr_{\rm cold}(\text{reject})&\le G(0.10653038)<0.049833,\\
 \Pr_{\rm hot}(\text{reject})&\ge
 G(0.09996515)-0.000010598>0.801916 .
 \end{aligned}
\]
Here $G(0.09996515)>0.80200598$ by the integer recurrence.
The subtracted term bounds the shortfall probability using the
Poisson weights in Section~\ref{app:arithmetic}.
Retaining the certified response bounds thus changes the feasibility
conclusion for the same sampled record under the stated perturbations.

\section{Independent checks of the response inequalities}
\label{app:checks}

A positive certificate requires a linear inequality for every
admissible template. An upper bound on power requires a realizable
pair with nonnegative amplitudes and admissible time profiles.
We check both claims using a second numerical implementation
on the same physical inputs.

\paragraph{Fourier and interpolation errors.}
The independent calculation uses period $L=2048$ and the
first 1024 positive frequencies. The program \texttt{replay.py}
runs the checks in the accompanying instrument package.
A piecewise linear continuum is
integrated by parts on each interval before Gaussian smoothing.
For the half-solar input templates, excluding the separately
integrated flat component, the mass is below 7 and the Gaussian
widths are between 3 and 9~eV. At absolute frequency index $k$ the attenuation
is bounded by $\exp[-9(2\pi k/L)^2/2]$. Bound the omitted series by
its first term and the geometric series with ratio given by the
first successive quotient. For the Lorentzian images put
$\Gamma=\sum_j a_j g_j$, where $a_j$ and $g_j$ are the line masses
and half-widths. For the $n$th pair of images, restricting the
Gaussian displacement to $|Z|\le120n$ bounds
$|x-x_j-Z|/(nL)$ by $0.21$. Divide the sum of the two Lorentzian
densities by $2g_j/[\pi(nL)^2]$. With $z=0.21$ this ratio lies between
\[
 1-\left(\frac{0.15}{L(1-z)}\right)^2
       \quad\text{and}\quad \frac{1+z^2}{(1-z^2)^2}.
\]
For the upper bound drop the squared half-width in the denominators.
For the lower bound use the average of the two inverse squares
and $(1+x)^{-1}\ge1-x$. The omitted Gaussian region is bounded by
the Gaussian tail and its maximum density there, times the unit
integral of the other factor. Its contribution is below $10^{-36}$.
Using $3.28<2\sum_{n\ge1}n^{-2}<3.30$ bounds the image density
between $1.04\Gamma/L^2$ and $1.22\Gamma/L^2$ up to this remainder.
After subtracting the midpoint, the image and omitted-frequency
errors together are below $1.2\cdot10^{-8}$ per eV for
$\Gamma\le0.527$.

At each edge use a degree-nine expansion of the primitive with
offset at most $0.36$~eV. The tenth-order remainder is bounded by
\[
 (2\cdot 7\cdot1024/L)\,
 \sup_{\omega\ge0}(\omega^9 e^{-9\omega^2/2})\,0.36^{10}/10!
 <2\cdot10^{-10}.
\]
The supremum is below two. On each shifted bin the primitive error
changes by the integral of the density error. The flat term cancels
and endpoints have zero measure. Variance interpolation uses Section~\ref{sup:width}.
The tabulated simulation inputs remain fixed.

\paragraph{Arithmetic conventions.}
The implementation assumes round-to-nearest IEEE binary64, gradual
underflow and the operation order used in the error budgets.
For unit roundoff $u=2^{-53}$ use $G(n,e)=ne/(1-ne)$ on each path
of $n$ operations with error at most $e$, charging absolute sums
when cancellation is possible. The phase expansions of degrees
24 and 40 at absolute angles at most 1 and 3.142 have error at
most $7\cdot10^{-14}$ and $10^{-12}$, respectively. Negative
real exponentials use scaling and repeated squaring. For
$\omega_-=3.14k/1024$ the coefficient error budget is
\[
 B_k=(3\cdot10^{-13}+10^{-13}k)
       (0.013/\omega_-+0.471/\omega_-^2+7)+8\cdot10^{-10}.
\]
The inverse powers come from the continuum boundary values and
slope changes. The last term multiplies the attenuation error by
the integrated spectral mass, avoiding cancellation in the
continuum formula. The radix-two transform has twelve stages.
Its error and the subsequent primitive evaluation cost at most
$2\cdot10^{-11}$ times the corresponding absolute sums. Put
$E=\sum_k2B_k/(L\omega_-)$ and $J=\sum_k14/(L\omega_-)$.
The per-edge allowance
$3.12[E+2\cdot10^{-11}(J+E)]+2\cdot10^{-10}<4\cdot10^{-8}$
includes the primitive remainder. The accompanying
\texttt{errors.py} checks scalar inequalities using rational arithmetic.

For a vector $w$ of 300 response weights, summation by parts now
bounds the error in a folded integral by
\[
 4\cdot10^{-8}\operatorname{TV}(w)
       +0.501\,(1.2\cdot10^{-8})\|w\|_1+10^{-8}.
\]
Here variation includes the jumps to zero at both ends. The last
allowance covers the final summation. For $A,W,V$ respectively,
the variation bounds are $36,43,65$ and the absolute sums at most
$213,932,424$. For either linear constraint they are $43,242$.
The resulting allowances in units of $10^{-6}$ are
$3,8,5.4,3.35$, respectively. These allowances quantify
calculation error for a specified response. Experimental calibration
determines the response family to which they apply.

\paragraph{Integer check of the folded integrals.}
For the independent integer calculation with 1024 positive modes,
the image correction is $1.13\Gamma/2048^2$. The residual density
error is below $1.2\times10^{-8}$ per eV. The primitive is expanded at each shifted
edge through order nine. Write $U=2^{30}$ and
$e=1/(2U)+10^{-15}+10^{-38}$. Every Gaussian width used in this
check exceeds $3.22$ eV. With $a_k=3.14k/1024$, $b_k=3.142k/1024$
and $E_{12}(x)=\sum_{h=0}^{12}x^h/h!$, the sum over orders one
through nine of the maximum absolute rounded Taylor coefficients
is at most
\[
 \frac7{2048}+0.002+9e+
 \frac{14}{2048}\sum_{k=1}^{1024}
 \frac{\sum_{j=1}^9 b_k^{j-1}/j!}{E_{12}((3.22a_k)^2/2)}
 <0.993251 .
\]
This follows by taking absolute values before summing the damped
modes. On each shift interval the Bernstein coefficients of an
offset power of order $j$ are bounded by $0.36^j$. Rounding these
powers and then the resulting sum costs at most $1/U$ in all.
The error per edge is therefore at most
$e/0.64+1/U+2\,10^{-10}<1.859\,10^{-9}$.
For a window with zero-extended weights $w$, multiply this bound by
$\operatorname{TV}(w)$ and add $0.501(1.2\,10^{-8})\|w\|_1$.
The split integer products in the residual sweep cost a further
$301\cdot64/(2\cdot2^{36})+2/U$ per window.
For interpolation in variance, each signed row multiplies the
node error by its absolute row sum, below $7.874633$. We charge
rounding of all six row entries and deduct both $0.00001216512$
and $0.000091$ from every variable-width lower control.
These bounds concern the specified spectral and response tables.

\section{Finite probability calculations}
\label{app:arithmetic}
In the main article the two outer Poisson means for the whole-window
comparison are $m_H=1736.462$ and $m_C=1839.76$.

For odds $x=s/t$ with positive integers $s,t$, compute the
binomial tail numerator by starting at $w_0=t^n$ and iterating
\[
 w_{j+1}=w_j(n-j)s/((j+1)t).
\]
Each $w_j$ is an integer. Divide the sum through the cutoff by
$(s+t)^n$. A randomized boundary adds its assigned fraction of
the next mass. For a Poisson mean $s/t$, take $K=2400$ in the
two outer experiments. Start with $w_0=t^K K!$ and set
$w_j=w_{j-1}s/(jt)$ through $K$. The unknown normalizer $Z$ is bounded by
\[
 T_K=\sum_{j=0}^{K}w_j\le Z\le
 T_K+\frac{w_Ks}{(K+1)t-s}.
\]
The upper bound follows by comparing successive tail ratios.
For example, the outer cold distribution function satisfies
\[
 \begin{aligned}
 F_C(1768)&\in[0.047622526516,0.047622526517],\\
 F_C(1769)&\in[0.050012127403,0.050012127404].
 \end{aligned}
\]
With subscripts for states,
the randomized fraction is
$(Z_C/20-\sum_{j\le1768}w_{C,j})/w_{C,1769}$.
Substituting interval endpoints gives power between
$0.786461265164$ and $0.786461265165$.

For large Poisson totals we use exponential bounds or an integer
calculation of the shortfall. For the latter, at $k=18199<\mu$
the sum of weights through $k$, divided by $w_k$, is bounded by
$\mu/(\mu-k)$ since the successive downward ratios are at most
$k/\mu$. Start with $10^{24}$ at $k$ and round each recurrence
down when computing 1600 terms to the right. This gives a lower
bound for the remaining mass in those units. Divide the upper
left mass by the sum of the upper left and lower right masses.
At $\mu=18780.79$ the result is below $0.000010598$.
\texttt{Reproduce127.py} and \texttt{signed\_check.py} use rational
comparisons for the quoted endpoints. The input calculations in
\texttt{response/} use floating-point enclosures with the precision
assumptions in Section~\ref{app:checks}.

The entry point \texttt{Decision/stat.py} repeats the decision
checks. For the isolation calculation in Section~\ref{app:graded-tv}
it uses $884$ samples, or $70.72$~ms. The rounded $70.70$~ms case
in the historical \texttt{checks128.py} is a separate calculation.

\section{A single counter with arbitrary nonnegative jumps}
\label{app:renewal}
This section extends the single-counter obstruction in the main article.

A counter that adds zero or one retains only the number of accepted
photons. We prove the same upper bound on guaranteed power for
arbitrary nonnegative integer updates with finite conditional mean.
Use the same two mutually absolutely continuous intensity measures
and the same independent public draw of a table. Given the table,
each event independently contributes a nonnegative integer according
to a measurable probability kernel on its mark. Only the sum and
table index are reported. Write $g_k(q,z)$ for the jointly measurable
probability of adding $k$ at mark $z$ under table $q$. For both base
measures $\nu_i$, require
$\sum_{k\ge1}k\int g_k(q,z)\,\nu_i(dz)<\infty$ for almost every $q$.
This condition is imposed table by table, even if the expectation
over the public draw is infinite.

Fix such a table. The possible positive jumps are the same on both sides.
If both positive-jump rates vanish, both sums vanish. Otherwise
divide the positive jumps by their
greatest common divisor. On each side the sum $S(t)$ is compound
Poisson with positive-jump rate $t\lambda$, jump probabilities
$p_k$ and finite mean jump $m>0$. Write $T_r$ for the sum of $r$
jumps and $T_0=0$. For $j\ge1$ define
\[
 u_j=\sum_{r\ge0}\Pr(T_r=j),\qquad
 h_j=\int_0^\infty\Pr(S(t)=j)\frac{dt}{t}.
\]
Set $u_0=1$. Since jumps are strictly positive, $0\le u_j\le1$.
Integrating the Poisson series and using exchangeability of the
$r$ jumps gives
\[
 h_j=\sum_{r\ge1}\frac{\Pr(T_r=j)}r,\qquad
 jh_j=\sum_{k=1}^j k p_k u_{j-k}.
\]
The first identity follows from Alili, Jedidi and Rivero
\cite[Lemma~4.7]{ajr} for a compound Poisson subordinator with
zero deterministic drift. The second is the
lattice convolution identity for the harmonic renewal measure
\cite[p.~278, after (1.6)]{stam}. We include the argument to explain
why mixing over log brightness produces the same leading term for
both spectra.

For $r\ge1$, the integral of the $r$th Poisson probability against
$dt/t$ is $1/r$. The arithmetic renewal theorem \cite{renewal} gives
$u_j\to1/m$, hence $jh_j\to1$ by dominated convergence with
summable majorant $k p_k$.

On each side mix $t=e^R$ for $R$ uniform on $[0,B]$, independently
of the table. For the resulting laws $q_i$ each positive mass
$q_i(j)$ is at most $h_{i,j}/B$. The mass at zero is $O(1/B)$
by integration of $e^{-\lambda t}/t$ from one to infinity.
The mass above $\lfloor e^B\rfloor$ is $O(1/B)$ by Markov's
inequality and the mean $\lambda m(e^B-1)/B$. Thus
\[
 1+\|q_0-q_1\|_{\rm TV}
 =\sum_{j\ge0}\max_i q_i(j)
 \le O(1/B)+\frac1B\sum_{j=1}^{\lfloor e^B\rfloor}\max_i h_{i,j}
 \longrightarrow1.
\]
The last step uses $\max_i h_{i,j}=(1+o(1))/j$. The stronger
summability of $h_{i,j}-1/j$ in absolute value
\cite{grubel,stam} gives an $O(1/B)$ bound for each fixed table.
We only use convergence for each table. The conditional
variations are measurable as countable sums of measurable differences
of masses. Their average bounds the joint variation with the public
index and tends to zero by bounded convergence. Any level-$\alpha$
rule has average cold rejection at most $\alpha$, and its guaranteed
hot power is at most its average hot rejection. Hence the optimal
guarantee is $\alpha$, attained by the constant test.
This argument also covers clipping a nonnegative running total at a
fixed upper limit, which is a deterministic function of the exact sum.
With signed updates, intermediate clipping can depend on arrival order.

\paragraph{How the renewal comparison gives the upper bound of Theorem~1.}
Logarithmic mixing also works for the signed finite jump sets of the main
article. We give the reduction to distinguish the earlier renewal
comparison \cite{grubel} from the statistical question of attaining
the bound. Here the increment rule is fixed. The clock used in the
proof may depend on the shape.

Rescale the active jumps to have greatest common divisor one. Write
$f(\theta)$ for their characteristic function conditional on a jump.
For nonzero drift $b$ let $\ell=1$ and
$f_*(\theta)=e^{i\,\mathrm{sgn}(b)\theta}$. For zero drift let
$\ell=2$ and $f_*(\theta)=\cos\theta$. For either walk use
$h_j=\sum_{n\ge1}\Pr(T_n=j)/n$ on the full integer lattice, with
$h_j^*$ for the reference walk. Then
\[
  h_0<\infty,\qquad \sum_{j\ne0}|h_j-h_j^*|<\infty .
\]
Indeed $1-f$ and $1-f_*$ vanish only at zero modulo $2\pi$, both
to order $\ell$. Their ratio extends smoothly there with positive
value. Thus the difference of their principal logarithms extends
smoothly around the circle and has absolutely summable Fourier
coefficients. To identify the coefficients of $-\log(1-f)$, expand
$-\log(1-rf)$ for $0<r<1$ and let $r\uparrow1$. The inequality
$|1-rf|\ge r|1-f|$ gives an integrable majorant of the form
$C+2\bigl|\log|\theta|\bigr|$ near zero. The individual coefficients converge
to $h_j$, including at zero. For $j\ne0$ the reference mass is
$1/|j|$ on the side of the drift, zero on the opposite side, and
$1/|j|$ on both sides for zero drift. The last formula follows
from $1-\cos\theta=|1-e^{i\theta}|^2/2$.

Fix the brightness floor $L$ and put $t_0=\max(1,L)$. Mix on
$[t_0,t_0e^{\ell B}]$ with density $1/(\ell Bt)$. Each nonzero mass is
at most $h_j/(\ell B)$. At zero, the empty record contributes at most
$(\ell B)^{-1}\int_{t_0}^\infty e^{-\lambda t}\,dt/t$ for jump rate
$\lambda>0$, and the other paths contribute at most $h_0/(\ell B)$.
The mass on $|j|>M=\lfloor e^B\rfloor$ is $O(1/B)$ by averaging
Markov's bound with $\mathbb E|S(t)|\le C t^{1/\ell}$ for $t\ge1$.
Since $\sum_{j=1}^M 1/j=B+O(1)$, summing positive differences gives
total variation $O(1/B)$ from the normalized $h_j^*$ on
$1\le|j|\le M$. The references are two one-sided laws and their
equal mixture. Testing against them and passing to a subsequence
as in Theorem~1 gives its upper bound. The window parameter $B$
tends to infinity at fixed $L$. The rates for attaining the bound
as $L$ grows require the separate constructions in the main text.

\paragraph{Can a nonnegative counter reproduce the signed decision?}
Consider the same two finite base measures and their brightness rays
as above. For disjoint measurable bands $A,V$, write $a=\nu(A)$,
$v=\nu(V)$ and let
\[
  G(\nu)=\Pr_\nu\{7N_V-67N_A\ge2581\}.
\]
The two counts are independent Poisson with means $a,v$. Assume
$7v_C<67a_C$ on the cold base and $7v_H>67a_H$ on the hot base.
Fix any nonnegative counter design covered by this section. Write
$R_\phi(\nu)$ for the rejection probability of a measurable randomized
decision based on its sum and the public table index. For any
class $\mathcal F$ of finite event intensity measures containing both rays,
\[
  \min_\phi\ \sup_{\nu\in\mathcal F}
             |R_\phi(\nu)-G(\nu)|=\tfrac12 .
\]
The loss compares marginal rejection probabilities. The probability
of disagreement under a coupling is a separate quantity.

\begin{proof}
At scale $t$ the signed sum divided by $t$ has mean $7v-67a$
and variance $(49v+4489a)/t$. Its threshold is $2581/t$.
Thus $G(t\nu_C)\to0$ and $G(t\nu_H)\to1$. If the uniform error
were at most $e<1/2$, choose $\delta>0$ with $e+\delta<1/2$.
Beyond a common scale $T\ge1$, the cold rejection probability would
be at most $e+\delta$ and the hot one at least $1-e-\delta$.
Apply the nonnegative counter bound at the start of this section with base measures
$T\nu_C,T\nu_H$. Scaling preserves their null sets and the
almost-everywhere finite-mean condition. This gives a contradiction.
A decision that rejects with probability $1/2$ regardless of the
report attains the bound.
\end{proof}

The supremum here ranges over arbitrarily large brightness on both rays.

\section{What event grading changes}
\label{sec:grading}

Resolve classifies high-resolution primary (Hp) events by their
separation from neighboring pulses on the same pixel \cite{resolve}.
The main analysis imposes the Poisson model on accepted events.
Isolation introduces dependence even for Poisson input. For
instance, a pixel can retain at most one event in an interval
shorter than the isolation time. A Poisson count of positive mean
has positive probability of at least two.

We give sufficient conditions for the two sampled-count rules
using a Poisson model at the trigger stage.
Use a finite observation region enlarged to include all relevant
neighbors. Model the raw triggers as independent inhomogeneous
Poisson processes on the pixels, with nonnegative integrable time
densities $\lambda_i$ in this region. On a continuous clock keep a
trigger when every other trigger on the same pixel lies farther
than $g=0.07072$~s from it. The comparison includes
triggers outside the selected observation intervals. This radius
is the 884-sample separation at $80\,\mu\mathrm{s}$ per sample in
the Resolve timing calibration \cite{clockresolve}. The usual
70.7~ms description rounds this value. Flight data carry an assigned
grade (\texttt{ITYPE}=0 for Hp). A reconstruction of isolation
requires the surrounding triggers, even those removed in screening.

We also decoded the \texttt{DELTIMES} binary table of each of
\href{https://heasarc.gsfc.nasa.gov/FTP/caldb/data/xrism/resolve/bcf/time/xa_rsl_coeftime_20190101v003.fits}{v003},
\href{https://heasarc.gsfc.nasa.gov/FTP/caldb/data/xrism/resolve/bcf/time/xa_rsl_coeftime_20190101v004.fits}{v004}
and \href{https://heasarc.gsfc.nasa.gov/FTP/caldb/data/xrism/resolve/bcf/time/xa_rsl_coeftime_20190101v005.fits}{v005}
of the Resolve timing calibration. The 116-byte row agrees across
the three files. Both \texttt{DTPRIMARY} and \texttt{DTMIDHIGH}
encode $0.07072$ seconds to the nearest binary64 value. We use
the nominal integer duration $884\times80\,\mu\mathrm s$.
This check identifies the interval, leaving the treatment of ties
and other grading logic separate.

Conditional on the locations, each potential mark is independent
of the other marks and its law depends only on the local position,
time and physical state. A measurable ordering of the finite
configuration lets us draw a subset without using those labels.
Independent marking gives a Poisson process on the space augmented
by the marks \cite[Theorem~5.6]{lastpenrose}.
This isolation model is Mat\'ern type~I thinning on each pixel.
The survival factor at pixel $i$ and time $t$ is
\[
 s_i(t)=\exp\!\left\{-\int_{t-g}^{t+g}\lambda_i(u)\,du\right\},
\]
where $\lambda_i$ includes triggers outside the two energy windows.
This follows by the Poisson void probability for the other points
\cite{hardcore}.

Let $H_{\rm post}$ be the emission scale after weighting by $s_i(t)$.
On the hot side require $H_{\rm post}\ge1359.25$ and expected
retained two-window count at least $yH_{\rm post}$, using the
yield $y$ in the applicable row of Table~\ref{tab:grade}.
At each location of positive two-window rate let $a,v$ be the local
rates of potential $A,V$ labels, respectively. Require $a\ge q_C v$ on the cold
side and $a\le q_H v$ on the hot side. Here $q_C$ is 0.1071 for
fixed width and 0.10658 for variable width, and $q_H$ is the
row's hot odds bound. These local constraints are stronger than
constraints on integrated proportions.

Given the two retained counts, the terminal rule uses the same
hypergeometric draw as in the baseline experiment. Equivalently, draw 18200 eligible retained
members uniformly without replacement using randomness independent
of their $A/V$ labels. Retain the null if there are too few.
Otherwise let $K$ count the sampled $A$ labels and reject for
$K$ at or below the cutoff in Table~\ref{tab:grade}. For the proof, condition on the trigger locations, the membership
indicators of $A\cup V$ and the chosen indices. The sampled $A$
indicators are then independent Bernoulli variables with possibly
different success probabilities.
Common uniforms compare their sum with the two endpoint binomial
laws for every sufficiently large realized sample. Integrating these
conditional bounds leaves the probability of a shortfall to control.
Divide each pixel's clock into half-open blocks of duration $g$.
Each contributes zero or one retained event in the union. Blocks
of one residue class modulo three depend on disjoint sets of
underlying triggers, up to null endpoints. For the total $M$, its
mean $\mu$ and the three subtotals $M_i$, H\"older's inequality
and $1+x\le e^x$ give
\[
 E e^{zM}\le\prod_{i=0}^2(E e^{3zM_i})^{1/3}
       \le\exp\{\mu(e^{3z}-1)/3\}.
\]
This is a three-class instance of the dependence bounds in
\cite{holder}. For $k=18199<\mu$, choose $z=\log(k/\mu)/3$.
The shortfall probability is at most
$\exp\{-[\mu-k+k\log(k/\mu)]/3\}$.
The following inputs retain the pairing of brightness and odds
within each release. The first two rows use fixed width and the
last two allow variable width. Each cutoff works across releases.

\begin{table}[htbp]\centering\caption{Performance bounds under the stated grading assumptions.
The cutoff applies to the sampled companion count.}\label{tab:grade}
\small
\begin{tabular}{@{}lrrrrr@{}}
\toprule
Release & Cutoff & Unit yield $\ge$ & Hot odds $\le$ &
 Shortfall $<$ & Power $>$\\
\midrule
3.1.3 &1694&13.80&0.09400&0.060833&0.93887\\
3.0.9 &1694&13.93&0.10005&0.008077&0.83706\\
3.1.3 &1687&13.82&0.09400&0.046162&0.95326\\
3.0.9 &1687&13.94&0.09992&0.006766&0.80557\\
\bottomrule
\end{tabular}
\end{table}

For each row, multiply the unit yield by 1359.25, bound the
shortfall as above and multiply the remaining probability by the
binomial lower bound at the listed odds. The size bounds use only
the cold label comparison and are below $0.04796624$ and
$0.04949285$ for the fixed and variable widths, respectively. These
guarantees concern the sampled-count rules. The main article analyzes
the pooled and signed reports under independent Poisson counts.

\paragraph{What a scale before isolation can guarantee.}
The exposure weights of Section~S1 leave the elapsed-time gaps
and neighboring trigger rates unspecified. Two distinct intensity
conditions enter the analysis. To verify
the retained yield, work on the space of triggers equipped with
their potential marks. Write the emission measure as a density $e$
relative to the intensity of this marked process. If $e\ge0$ and
$ye$ is bounded by the indicator of eligible $A,V$ triggers,
integrating against the survival factor gives the required yield.
A second condition bounds the surviving scale from above.
Let $H$ be the scale before isolation. Partition the retained time
on each pixel into intervals of length at most $g$. Write $B>0$
for the total number of blocks and $h_b$ for the emission mass
in block $b$, so that $\sum_b h_b=H$. Suppose the mean number of
raw triggers in \emph{each} block is at least $y_0 h_b$. This
condition must be checked before grading. Each isolation window
contains the block of its central point. Consequently, for $y_0\ge0$,
\[
 H_{\rm post}\le\sum_b h_b e^{-y_0 h_b}
 \le\sum_b\frac{h_b}{1+y_0 h_b}
 \le\frac{H}{1+y_0 H/B}.
\]
The last inequality follows from concavity.

For example, suppose each of the 34 pixels has at most
$867+884+938=2689$ contiguous pieces with total duration at most
$1000T$ seconds. Partition each piece separately into intervals
of length $g$ and one shorter interval if needed. Rounding up
each quotient gives $B\le34(1000T/g+2689)$. At $y_0=13.75$ and
$g=0.07072$~s the reference level $H=642(0.96)T/T_0$ gives
$H_{\rm post}<1359.199331$. Reaching $1359.25$ requires
$H>1359.317055940$ under these assumptions. The required surviving scale therefore calls for an additional
condition beyond the reference floor. Further fragmentation of the schedule
requires a new bound on $B$.

Consider a single pixel illuminated during one interval shorter
than $g$, with zero trigger rate elsewhere. Suppose the mean number
of raw triggers in this pulse tends to infinity in either class. A
trigger survives exactly when the pulse contains one trigger. Hence
the probability of the empty report tends to one under both classes.
Their reports become arbitrarily close at high incident brightness.
Operational use requires checking the retained scale, label probabilities,
losses, pile-up and cross-talk.

\paragraph{When the proportions vary.}
For a source with time-dependent line ratios, integrated spectral
bounds are easier to defend than local ones. Section~\ref{app:graded-tv}
bounds the error for the two counts using the concentration of
potential triggers in their own windows. Under its rate limits and the spectral and
total-count conditions on the retained means, the variable-width rule with cutoff 1686 has size below $4.9689\%$
and power above $80.1173\%$. The local and concentration conditions
refer to the prospective trigger process.

\section{An isolation bound using integrated spectral proportions}
\label{app:graded-tv}

A variable source may obey the integrated odds bounds while crossing
the local thresholds of Section~\ref{sec:grading} during the observation.
We combine integrated odds with bounds on retained counts and rates.
All spectral constraints in this section refer to expectations
\emph{after} grading.

Schuhmacher \cite{schuhmacher} studies approximation of point
processes after dependent thinning. Hlyniana's second-order product
density for inhomogeneous input \cite[Lemma~4, Equation~(3) in the
preprint]{hlyniana} gives the pair factor below upon retaining
isolated points and marking them independently conditional on location.
For homogeneous input, Theorems~2 and 4 in that preprint bound
process errors in total variation and $d_2$, respectively. Our target
is joint total variation for two counts with time-varying illumination.
We use a reduced Palm coupling \cite[Theorem~2.6]{bbrown} and
coordinate estimates for the Poisson equation. Pairing each external
overlap interval with its neighboring exclusion interval converts
the resulting integral to a bound involving only two rates.

Use the independent marked Poisson model of Section~\ref{sec:grading}.
For a pixel and time $x$, let $B_x$ be the same-pixel interval
of radius $g$, including times outside the cuts. Write $\lambda$
for the finite intensity of all triggers on the enlarged observation
region, with an integrable time density on each pixel. Let $\lambda_i$ denote the intensity of
potential triggers of label $i\in\{A,V\}$ in the eligible times,
before grading. Put
\[
 \rho_i(dx)=e^{-\lambda(B_x)}\lambda_i(dx),\qquad
 \mu_i=\int\rho_i(dx)<\infty.
\]
A zero mean forces a zero count almost surely. Omit such coordinates
from sums and quotients in the proof and put their rates $r_i$ equal
to zero. We keep the zero counts in the test. For the remaining counts
$N$ let $\pi$ be the product of Poisson laws with the corresponding
means. Use $d_{\rm TV}(P,Q)=\sup_B|P(B)-Q(B)|$. Define
\begin{align*}
 D_{ij}&=\iint\left|
 {\bf1}_{\{y\notin B_x\}}e^{\lambda(B_x\cap B_y)}-1\right|
          \rho_i(dx)\rho_j(dy),\\
 c_{ij}&=\frac{\sqrt{1+{\bf1}_{\{i=j\}}}}{2\sqrt{\mu_i\mu_j}},
 &\Psi(c)&=\begin{cases}
 c\log(2/c)+c^2/4,&0<c<2,\\
 1,&c\ge2 .
 \end{cases}
\end{align*}
The following bound controls the change in rejection probability
for every randomized decision on the two counts.
\begin{equation}\label{eq:graded-tv}
 d_{\rm TV}(\mathcal L(N),\pi)\le\sum_{i,j}D_{ij}\Psi(c_{ij}).
\end{equation}
The expression charges both lost close pairs and dependence between
events whose isolation intervals overlap.

\begin{proof}
We use the immigration and death construction for Poisson approximation
\cite[Lemmas~1--3]{bar88} and the point process formulation in \cite{chenxia}. For $0\le h\le1$, let $P_t h(n)$ be the
expectation of $h$ after independently retaining each of the $n_i$
entries with probability $e^{-t}$ and adding independent Poisson
counts of means $\mu_i(1-e^{-t})$. With
$\Delta_i f(n)=f(n+e_i)-f(n)$, put
$f(n)=-\int_0^\infty(P_t h(n)-\pi h)\,dt$.
Coupling the surviving initial particles to surviving stationary
particles bounds the integrand by $e^{-t}\sum_i(n_i+\mu_i)$.
The same coupling with one additional initial particle gives
$|\Delta_i P_t h|\le e^{-t}$. The transition rule has the semigroup
property by composition of thinnings and Poisson additions.
At time zero its derivative on a bounded function is obtained
by the single birth and single death terms at each fixed $n$.
Apply this derivative to $P_t h$ and integrate in $t$ to obtain
\[
 \sum_i\{\mu_i\Delta_i f(n)-n_i\Delta_i f(n-e_i)\}
 =h(n)-\pi h,
\]
omitting the death term when $n_i=0$.

For clarity we derive the coordinate estimate used here. The
smoothing step also follows from \cite[Corollary~4.2, first inequality in (4.5)]{roos17}.
Two forward differences of $P_t h$ contribute $e^{-2t}$.
Set $s=1-e^{-t}$, $a_i=s\mu_i$. Moving both differences onto
the independent masses of $Z_i\sim{\rm Pois}(a_i)$ gives the
centered multiplier
\[
 \begin{cases}
 (Z_i-a_i)(Z_j-a_j)/(a_i a_j),&i\ne j,\\
 ((Z_i-a_i)^2-Z_i)/a_i^2,&i=j.
 \end{cases}
\]
Its second moment is $4c_{ij}^2/s^2$. Pair it with $h-1/2$ and
also use the elementary bound of two on a second difference of
$h$. This yields
\[
 \|\Delta_i\Delta_j f\|_\infty
 \le\int_0^1(1-s)\min(2,c_{ij}/s)\,ds=\Psi(c_{ij}).
\]

Following the isolation coupling in \cite[Section~5]{penrose18},
clear $B_x$ and insert a trigger of label $i$ at $x$. Let $N^x$
count the retained events after this operation, excluding the
inserted point. The Poisson insertion formula
\cite[Theorem~4.1]{lastpenrose} and independence
outside $B_x$ give
\[
 \mathbb E[N_i\Delta_i f(N-e_i)]
   =\int\mathbb E[\Delta_i f(N^x)]\,\rho_i(dx).
\]
Inside $B_x$ other retained events can only be lost. Outside it
they can only be gained, since survival at $y$ now has probability
$e^{-\lambda(B_y\setminus B_x)}$. The expected number of changed
retained events of label $j$, integrated against $\rho_i(dx)$,
is therefore $D_{ij}$. This bounds the integral of
$\mathbb E|N_j-N_j^x|$. Take expectations in the generator equation
and telescope the changes of $\Delta_i f$ along the coordinates
to obtain \eqref{eq:graded-tv}.
\end{proof}

\subsection{A condition involving only two rates}

Suppose $\lambda_i(dx)=u_i(x)\,dx$, using counting measure on pixels
and time in seconds. The potential rate $u_i$ counts triggers that
would have label $i$ if isolated. It is zero outside the observation
cuts. Let $s_x=\exp[-\lambda(B_x)]$. The rate relevant to the
error is the potential rate averaged at retained events,
\[
 r_i=\frac{\int s_xu_i(x)^2\,dx}{\mu_i}.
\]
The rates weight the potential label intensity by the locations
where those labels survive. We claim
\begin{equation}\label{eq:paired}
 D_{ij}\le 2g\sqrt{\mu_i\mu_j r_i r_j}.
\end{equation}

To prove this, set
$H_x(y)=s_y|{\bf1}_{\{y\notin B_x\}}e^{\lambda(B_x\cap B_y)}-1|$.
On the same pixel pair each $y$ with $g<y-x<2g$ with $z=y-g$.
Writing $J=B_x\cap B_y$, we have $J\subset B_z$ and
\[
 H_x(y)\le1-e^{-\lambda(J)},\qquad
 H_x(z)=s_z\le e^{-\lambda(J)}.
\]
Reflect the construction to cover the left half of the interval.
On other pixels and at distances greater than $2g$ the integrand
vanishes. Thus the support of length $4g$ contributes at most
$2g$ to $\int H_x(y)\,dy$. The kernel $s_xH_x(y)$ is symmetric.
Apply Cauchy--Schwarz to
$u_i(x)u_j(y)$ under this kernel to get \eqref{eq:paired}.

\paragraph{An explicit design condition.}
Suppose $r_A\le R_A=0.0002$ and $r_V\le R_V=0.0018$ per second.
Each pixel contributes at most 787851 seconds of retained time.
Cauchy--Schwarz gives
$\mu_i^2\le(\int_{\{u_i>0\}}s_x\,dx)\mu_i r_i$,
where the integral counts eligible pixel time.
Thus $\mu_i\le M_i=34(787851)R_i$. Put
\[
 b_{ij}=\frac{\sqrt{1+{\bf1}_{\{i=j\}}}}{2\sqrt{M_iM_j}},
 \qquad L_{ij}=\log(2/b_{ij})+b_{ij}/4 .
\]
Since $\Psi(c)/c$ is nonincreasing and $c_{ij}\ge b_{ij}$, we have
\[
 d_{\rm TV}(\mathcal L(N),\pi)
 \le2g\left[\frac{R_A L_{AA}+R_V L_{VV}}{\sqrt{2}}
       +\sqrt{R_A R_V}\,L_{AV}\right]<0.00326093 .
\]

Let $a=\mu_A$ and $v=\mu_V$. Use the integrated response and
contamination bounds of Section~\ref{sup:width} on the retained
means. On the cold side we need
$a\ge(0.10658+0.000014333/1.001)v$, which uses $V\subseteq W$.
On the hot side we need $a\le0.099905188v$ and $a+v\ge18689.81$.
Use the full hot bound here. The rounded value $0.09992$ suffices
for the local comparison in Table~\ref{tab:grade}.

Sample as in Section~\ref{sec:grading} and reject for $K\le1686$,
retaining the null if there are fewer than 18200 observations.
Given the two counts, the rejection probability is a fixed function
of them with values in $[0,1]$. Under the reference law $\pi$,
conditional on a sufficient total, $K$ is binomial with success
probability $a/(a+v)$. At $a+v=0$ the rejection probability is zero.
The bounds from the integer recurrence in Section~\ref{app:arithmetic}
are
\[
 \begin{aligned}
 B_{1686}(0.10658+0.000014333/1.001)&<0.04642802,\\
 B_{1686}(0.099905188)&>0.80564388 .
 \end{aligned}
\]
For $t=0.0266$ the reference probability of a hot shortfall is at most
\[
 \exp\{18199t+18689.81(e^{-t}-1)\}<0.001501 .
\]
Indeed the fourth Taylor polynomial gives $e^{-t}<0.973750665$.
The exponent is below $-6.50165$ and the first 65 terms for
$\exp(6.50165)$ suffice. Transfer through \eqref{eq:graded-tv}
now gives, under the graded law,
\[
 \begin{aligned}
 \mathrm{size}&<0.04642802+0.00326093<0.049689,\\
 \mathrm{power}&>0.80564388(1-0.001501)-0.00326093>0.801173 .
 \end{aligned}
\]
The transfer holds under the given restrictions on the two rates
and the retained means. Below we quantify the pixel time these
conditions require.

\paragraph{What the totals leave undetermined.}
In the timing model alone, place 1600 pulses on each of 34 pixels,
each shorter than $g$, with gaps greater than $2g$. Each pulse
has trigger mean one, with zero intensity elsewhere. All labels are
in $A\cup V$. A pulse contributes one retained event exactly when
it contains one trigger. Thus the total is $\mathrm{Bin}(m,p)$ with
$m=54400$, $p=e^{-1}$ and mean $\mu=mp$. At a frequency satisfying
$1-\cos t=1/(2\mu)$ compare the moduli of the characteristic functions.
Using $|e^{itj}|=1$ gives
\[
 d_{\rm TV}(\mathrm{Bin}(m,p),\mathrm{Pois}(\mu))
 \ge\tfrac12\left[
 \left(1-\frac{1-p}{m}\right)^{m/2}-e^{-1/2}\right]>0.061 .
\]
This example isolates the effect of timing on total variation
at fixed mean. It concerns a distributional error, whereas the
spectral calculation uses the error of one specified decision.
The Resolve
\href{https://heasarc.gsfc.nasa.gov/docs/software/lheasoft/help/rslbratios.html}{\texttt{rslbratios}}
diagnostic checks quadrant rates in one-second bins on unfiltered
data. The two rates here also depend on variations within a bin
on the shorter isolation scale.

\subsection{How much pixel time does the rate condition require?}

Suppose $J$ contains the support of the potential $V$ rate.
Cauchy--Schwarz gives $v\le r_V\int_J s_x\,dx$ when $v>0$.
The hot count and odds bounds thus require
\[
 \int_J s_x\,dx \ \ge\
 \frac{18689.81}{(1+0.099905188)\,0.0018}
 > 9440111.64876 \quad\text{pixel-seconds}.
\]
At most 787851 seconds per pixel implies that at least 12 distinct
pixels must contribute. If the full lower yield from
Section~\ref{sup:width} is available after grading at a retained
scale of at least 1359.25, the numerator improves to
$13.821081428(1359.25)>18786.30$. Then more than 9488848
pixel-seconds are needed, requiring at least 13 pixels. These
are necessary conditions for the stated guarantee. A pixel
contributes through its accumulated live time, so the pixels may
operate at different times.

\paragraph{Two feasible spectra within the model.}
To see how the assumptions can be met, use all 34 pixels for the
full retained duration $T$ in ks at a pre-isolation scale
$h=1380/(34000T)$ per pixel per second. We choose 1380 as the
pre-isolation scale to provide room for losses. Suppose the tabulated
responses describe the potential labels of isolated triggers.
Assume a total trigger rate at most 0.1 per second per pixel
throughout every isolation neighborhood, including times outside
the cuts. Then $s_x\ge1-2(0.07072)(0.1)=0.985856$ and
$H_{\rm post}\ge1360.48128$.

Use pure $P$ at node 146 and $\Delta\in[0.376,0.740]$.
The same response calculation as in Section~\ref{app:checks}
gives the following bounds across the pixels and the allowed
response mixtures.
\begin{center}
\begin{tabular}{@{}lcc@{}}
\toprule
Release & Unit $A+V$ yield & Upper bound on $A/V$\\
\midrule
3.1.3 & $[13.821179,14.204118]$ & $0.093593$\\
3.0.9 & $[13.942513,14.302562]$ & $0.099896$\\
\bottomrule
\end{tabular}
\end{center}
In particular the retained total mean exceeds 18803.45. For the
cold example use fully transmitted $C$ at node 137 at the same
scale, without residual or instrumental emission. Its designated
line fraction exceeds 0.640 and its local $A/V$ exceeds 0.2207.
Positive common survival factors preserve both inequalities.
In both examples $u_A<0.000153$ and $u_V<0.000671$ per second,
so $r_i\le\sup u_i$ suffices. The two examples obey both sets
of variable-width conditions. The two tests use different cutoffs.

For one explicit construction take Poisson arrivals weighted by
the tabulated area on the incident grid, and assign one of
the labels $A,V,W\setminus V$ or other using the response row.
These label probabilities are nonnegative and sum to one with
the last category filled by the remainder. Even before discarding
unused labels the in-grid rate is bounded by
$22h[7+0.002(300)(0.501)]<0.00828$ per second. Here 22 bounds
the effective area, 7 bounds the nonconstant spectral mass and
only $P$ adds the constant term. One admissible construction
sets all other trigger rates to zero, including those outside
observation cuts. Actual live time, unobserved triggers, response
applicability and out-of-grid contributions require separate
physical checks.

\subsection{If the separation is tested in integer samples}
\label{app:ticks}

Consider a separate clock model. On the same pixel let a second
trigger exclude the first when their integer sample indices differ
by at most $m$. A difference of 884 is allowed for $m=883$ and
excluded for $m=884$. Several triggers can fall in the same sample.
Ties now have positive probability for suitable intensities.
Table~5.2 of the Resolve guide \cite{resolve} requires both gaps to
exceed the high-resolution threshold. Using 884 samples for this
threshold gives the $m=884$ convention.

For either convention, put $d=0.07072/(m+1/2)$ seconds.
Place the points of sample $j$ independently and uniformly in
$[jd,jd+d/2)$ on an auxiliary clock. Two points lie within
$0.07072$ seconds exactly when their sample indices differ by at most
$m$. Indeed, the distance for a difference of $m$ is strictly less
than $(m+1/2)d$, while the distance for a difference of $m+1$ is
strictly greater. The entire exclusion relation is preserved. This
includes other triggers in the same sample and those outside the
observation cuts.

With independent Poisson counts by pixel, sample and potential
label (including eligibility), this construction gives a diffuse marked Poisson process
by independent uniform placement conditional on each count.
We keep each trigger's original eligibility mark. The test depends
only on the isolated counts, which the placement preserves.
Apply the preceding bound on this auxiliary clock.
In particular, its domain, the two rates and the retained means
must be checked there. Take $J$ to be the union on each pixel of
the occupied half cells where an eligible label can occur and require
the sum of their lengths $d/2$ to be at most $34(787851)$ pixel-seconds.
A cell with expected potential count $b_i$ has density $2b_i/d$ on its occupied half. In terms of the physical
sample duration $\tau=80\,\mu\mathrm s$, the conversion from $b_i/\tau$
to this density multiplies it by $2\tau/d<2.002$.

For example, suppose the potential count per sample divided by
$\tau$ is bounded by $0.000067$ in $A$ and $0.000671$ in $V$ for
the hot example above. Halve the cold example's intensity, so its
corresponding bounds are $0.000153/2$ and $0.000671/2$.
Both pairs meet the auxiliary rate bounds. Require the expected number of all triggers
in each sample on each pixel to be at most $0.1\tau$, including
neighbors outside the cuts. Survival is then at least
$1-0.1(2m+1)\tau$. A hot scale of 1380 retains more than 1360.47.
Given a potential two-window mean of at least $1380(13.821179)$,
the retained mean exceeds 18803. The rate bounds use the
auxiliary clock and the same spectral constraints on retained means.
A flight application uses the convention implemented by its
grading system.

\renewcommand{\refname}{References cited in the supplement}